\documentclass[11pt,a4paper]{article}
\usepackage[T1]{fontenc}
\usepackage[margin=27mm,top=26mm,bottom=27mm,headheight=15pt,headsep=13pt]{geometry}
\usepackage{amsmath,amsthm,mathtools,newtxtext,newtxmath}
\usepackage{enumitem,fancyhdr,xcolor,booktabs,microtype}
\definecolor{ink}{RGB}{22,67,88}
\usepackage[colorlinks=true,linkcolor=ink,citecolor=ink,urlcolor=ink,bookmarksdepth=2]{hyperref}
\usepackage{bookmark}
\usepackage{tikz}
\definecolor{navy}{HTML}{173852}
\definecolor{pine}{HTML}{006A64}
\definecolor{rust}{HTML}{A63B22}
\ifdefined\pdfglyphtounicode
  \begingroup
  \def\mapmathop#1#2{\pdfglyphtounicode{#1text}{#2}\pdfglyphtounicode{#1display}{#2}}
  \mapmathop{product}{220F}\mapmathop{summation}{2211}
  \mapmathop{intersection}{22C2}\mapmathop{union}{22C3}
  \mapmathop{logicaland}{22C0}\mapmathop{logicalor}{22C1}
  \mapmathop{unionsq}{2A06}\mapmathop{circlemultiply}{2A02}
  \def\mapmathdelim#1#2{%
   \pdfglyphtounicode{#1big}{#2}\pdfglyphtounicode{#1Big}{#2}%
   \pdfglyphtounicode{#1bigg}{#2}\pdfglyphtounicode{#1Bigg}{#2}}
  \mapmathdelim{parenleft}{0028}\mapmathdelim{parenright}{0029}
  \mapmathdelim{bracketleft}{005B}\mapmathdelim{bracketright}{005D}
  \mapmathdelim{braceleft}{007B}\mapmathdelim{braceright}{007D}
  \mapmathdelim{floorleft}{230A}\mapmathdelim{floorright}{230B}
  \mapmathdelim{ceilingleft}{2308}\mapmathdelim{ceilingright}{2309}
  \endgroup
\fi
\hypersetup{pdftitle={Representing Rank-Four Matroids with Binary Quotients},
 pdfsubject={Representation fields and skew characteristic sets},pdfauthor={Yanru Chen, Ang Li, Suijie Wang}}
\setlist[enumerate]{label=(\roman*),ref=\roman*,leftmargin=2em,itemsep=2pt,topsep=4pt}
\numberwithin{equation}{section}
\newtheorem{theorem}{Theorem}[section]
\newtheorem{lemma}[theorem]{Lemma}
\newtheorem{proposition}[theorem]{Proposition}
\newtheorem{corollary}[theorem]{Corollary}
\theoremstyle{definition}
\newtheorem{example}[theorem]{Example}
\newcommand{\Q}{\mathbb Q}
\newcommand{\R}{\mathbb R}
\newcommand{\Z}{\mathbb Z}
\newcommand{\F}{\mathbb F}

\newcommand{\E}{\mathcal E}
\newcommand{\Sp}{\mathcal S}
\newcommand{\class}{\mathcal C}
\newcommand{\onto}{\twoheadrightarrow}
\DeclareMathOperator{\rk}{rank}
\DeclareMathOperator{\si}{si}

\DeclareMathOperator{\Spec}{Spec}
\newcommand{\PP}{\mathbb P}
\newcommand{\Ch}{\mathbb P_0}
\DeclareMathOperator{\SC}{SC}
\DeclareMathOperator{\FSC}{FSC}
\DeclareMathOperator{\GL}{GL}
\DeclareMathOperator{\Mat}{Mat}
\newcommand{\arx}[1]{\href{https://arxiv.org/abs/#1}{arXiv:#1}}
\allowdisplaybreaks[1]

\begin{document}
\thispagestyle{plain}
\setcounter{tocdepth}{1}
\begingroup
\hypersetup{linktoc=all,linkcolor=black,urlcolor=black}
\centering
{\huge\bfseries Representing Rank-Four Matroids\\
with Binary Quotients\par}
\vspace{1.35\baselineskip}
\begin{tabular}{@{}c@{\hspace{2.5em}}c@{\hspace{2.5em}}c@{}}
\large Yanru Chen & \large Ang Li & \large Suijie Wang\\[2pt]
\href{mailto:yanruchen@hnu.edu.cn}{\small yanruchen@hnu.edu.cn} &
\href{mailto:leonli@hnu.edu.cn}{\small leonli@hnu.edu.cn} &
\href{mailto:wangsuijie@hnu.edu.cn}{\small wangsuijie@hnu.edu.cn}
\end{tabular}\par
\vspace{7pt}
{\small\itshape School of Mathematics, Hunan University, Changsha 410082, Hunan, P.~R.~China\par}

\vspace{16pt plus 1fill}
\begin{minipage}{.92\textwidth}
\renewenvironment{abstract}
  {{\centering\normalfont\Large\bfseries\abstractname\par}\smallskip
   \setlength{\baselineskip}{14.1pt}
   \setlength{\parindent}{1.25em}\setlength{\parskip}{2pt}\noindent\ignorespaces}
  {\par}
\begin{abstract}
We determine how the rank of a binary quotient restricts the
representations of a rank-four matroid. With a rank-three binary
quotient, representability over a field of characteristic zero is
equivalent to the existence in that field of a root of a single
nonzero polynomial over \(\Q\). Every such condition occurs.
Rational representability is decidable in polynomial time from the
bases. With a rank-two binary quotient but none of rank three, it is
many-one equivalent to Hilbert's tenth problem over \(\Q\).

An \(n\)-folded skew representation realizes \(n\) times the rank
function by subspaces over a division ring. For a binary matroid
the characteristics admitting some finite fold form either \(\{2\}\)
or the set of all characteristics. Already for rank-four matroids
with a rank-three graphic quotient, every \(\Sigma^0_2\) set occurs.
At any fixed fold the possible sets for finite matroids are the
finite sets of primes and the sets containing zero with computably
enumerable complement. The case \(n=1\) answers Ingleton's question.
Given such a set \(X\) and any \(\Sigma^0_2\) superset \(Y\), a single
matroid realizes \(X\) at the prescribed fold and \(Y\) when the
fold varies.

Suppose a rank-four matroid with a rank-three binary quotient is
representable over \(\R\) but not over \(\Q\). Then every
characteristic admitting a folded skew representation already
admits a field representation. The proof uses projection between
two lines. Incidences on three lines can encode group equations.
\end{abstract}
\end{minipage}\par

\vspace{15pt plus 1fill}
\begin{minipage}{.92\textwidth}
{\noindent\normalfont\Large\bfseries\contentsname\par}
\medskip
\makeatletter
\renewcommand*\numberline[1]{\makebox[0pt][r]{#1.\hspace{.8em}}}
\renewcommand*\l@section[2]{%
  \noindent\hspace*{2.1em}#1\nobreak\enspace%
  {\color{black!32}\leaders\hbox to .66em{\hss.\hss}\hfill}%
  \nobreak\makebox[1.45em][r]{#2}\par}
\setlength{\parskip}{4pt}
\@starttoc{toc}
\makeatother
\end{minipage}\par

\vspace{15pt plus 1.5fill}
\begin{minipage}{.92\textwidth}
\small\raggedright
\hrule height .3pt\relax\medskip
\par
\smallskip
\settowidth{\hangindent}{\emph{Keywords.}\enspace}
\par
\end{minipage}\par
\endgroup

\newpage
\section{Introduction}\label{sec:intro}

Let \(N\) be a rank-four matroid with a rank-three binary quotient.
Whether a field of characteristic zero represents \(N\) depends only
on whether it contains a root of a single polynomial over \(\Q\).
Yet the set of characteristics of division rings representing \(N\)
can be noncomputable. We study how these two phenomena depend on the
rank of the quotient and on the geometry of its parallel classes.

\subsection{Binary quotients and representability}
All matroids are finite and labelled. We write \(r_N\) for the rank
function of \(N\), \(r(N)\) for its rank, \(\si(N)\) for its
simplification and \(M(G)\) for the cycle matroid of a graph \(G\)
\cite{Oxley}. We write \(N\onto Q\) when the ground sets agree and
every flat of \(Q\) is a flat of \(N\). Then \(Q\) is a \emph{quotient}
of \(N\), and \(N\) is a \emph{lift} of \(Q\). The lift is elementary
when the ranks differ by one. The definition involves only the
flats, so it requires no map between representing matrices.

A field is commutative throughout. A matrix over a field represents
\(N\) if its linearly independent column sets are exactly the
independent sets of \(N\). A matroid is binary if it is representable
over \(\F_2\). We compare the three classes
\[
 \class_j=\{N:r(N)=4,\ N\onto Q\text{ for some binary }Q
                    \text{ of rank }4-j\},\qquad 0\le j\le2.
\]
Thus \(\class_0\) is the class of binary rank-four matroids.
Projection from a nonloop in a binary representation and transitivity
of quotients give \(\class_0\subseteq\class_1\subseteq\class_2\).

Let \(\PP\) denote the primes and put \(\Ch=\{0\}\cup\PP\).
Write \(\chi_{\rm lin}(N)\) for the set of characteristics of fields
representing \(N\). For a division ring \(D\) and \(n\ge1\), an
\emph{\(n\)-folded skew representation}
of \(N\) assigns subspaces \(V_e\) of a common left \(D\)-space
such that
\[
       \dim_D\sum_{e\in A}V_e=n\,r_N(A)\qquad(A\subseteq E(N)).
\]
At fold one this is ordinary skew representability. Over a field
we call such a representation multilinear. For loopless matroids
this is the subspace description of Pendavingh and van Zwam
\cite[Definition~4.1 and Theorem~4.3]{PvZ}, with left and right
interchanged by passing to the opposite ring. We use the terminology
of B\'erczi et al.\ \cite[\S2]{BG}. Let \(\FSC_n(N)\) consist of
the characteristics of the division rings supporting such a
representation. Taking direct sums gives
\[
 \SC(N)=\FSC_1(N)\subseteq\FSC_n(N)\subseteq
       \FSC(N):=\bigcup_{k\ge1}\FSC_k(N).
\]

The two problems change at different quotient ranks.
In \(\class_0\) all these characteristic sets equal \(\Ch\) for
regular matroids and \(\{2\}\) otherwise (Proposition~\ref{prop:binary}).
Already in \(\class_1\), every set \(\FSC(N)\) that occurs for a
finite matroid occurs with a graphic quotient of rank three.
Rational representability is still decidable in polynomial time in
\(\class_1\). Passing to \(\class_2\setminus\class_1\) allows us to
encode arbitrary polynomial equations over \(\Q\).

\subsection{Representation fields and rational representability}
Write \(\Sp(N)\) for the class of characteristic-zero fields
representing \(N\) and \(\E(K)\) for the class of fields into which
a given number field \(K\) embeds.

\begin{theorem}\label{thm:main}
For every \(N\in\class_1\) there is a finite list of number fields
\(K_i\) such that
\begin{equation}\label{eq:union}
                 \Sp(N)=\bigcup_i \E(K_i).
\end{equation}
Conversely every such union, including the empty union, occurs for a
simple \(3\)-connected member of \(\class_1\). For a nonempty union
one can require all but four points to be in a plane and the four
remaining points to be independent.
\end{theorem}

The polynomial is the product of the minimal polynomials of primitive
elements of the \(K_i\), with empty product one. A single list of
incidences can require \(\sqrt2\) or \(\sqrt3\). A direct sum would
require both. The incidences must agree at roots of different factors.

Oxley \cite[Problems~6.8.15 and~15.1.6]{Oxley} asks whether rational
representability is decidable. Our input is the ground set and the
complete list of bases. Write \(\mathrm{H10}(\Q)\) for deciding
whether a multivariate integer polynomial has a rational zero.
\begin{theorem}\label{thm:decision}
For rank-four matroids the following hold.
\begin{enumerate}[itemsep=.35\baselineskip,topsep=3pt]
\item Membership in $\class_1$ and rational representability on
$\class_1$ are decidable in deterministic polynomial time.
For $N\in\class_1$, one can compute in polynomial time a polynomial
$p\in\Q[T]$ such that, for every subfield $F\subseteq\R$,
\[
 N\text{ is representable over }F
 \quad\Longleftrightarrow\quad
 p\text{ has a root in }F.
\]

\item On $\class_2\setminus\class_1$, rational representability is
many-one equivalent to $\mathrm{H10}(\Q)$. This holds even for
simple $3$-connected matroids with all but four points in a plane
and a representing matrix supplied over any fixed number field
$K\ne\Q$.
\end{enumerate}
\end{theorem}

Part (ii) asserts computable reductions, with no polynomial time
bound. The negative answer to \(\mathrm{H10}(\Q)\) reported in
\cite{BB,OpenAI} would imply undecidability even with the supplied
matrix. Our reductions use neither preprint. Over \(\R\) the change
is from polynomial time to completeness for the existential theory
of the reals (\(\exists\R\)), by the rank-three result of Kim,
de Mesmay and Miltzow~\cite[Theorems~1 and~2]{KMM}.

Both proofs use geometry that recurs over division rings.
In part (i), if a simple \(N\) has a real but no rational
representation, two intersecting lines contain all but five points
and a real number field of degree at most
\(\lfloor(|E(N)|-3)/2\rfloor\) suffices (Theorem~\ref{thm:upper}).
In part (ii), Lemma~\ref{lem:fourout} embeds any simple rank-three
matroid in a plane with four exterior points. It preserves
representability over every infinite field and the characteristic
set at every fold. We use it again in Section~\ref{sec:addition}.

\subsection{Fixed and variable folds}
Ingleton \cite{I} asked which sets occur as \(\SC(N)\), in the
formulation of Oxley \cite[p.~221, before Problem~6.8.1]{Oxley}.
We ask which pairs \((\FSC_n(N),\FSC(N))\) occur for each \(n\).

A set is computably enumerable (c.e.) if a program can list its
members. A set \(Y\) is \(\Sigma^0_2\) if \(q\in Y\) can be
expressed as \(\exists i\,\forall s\,R(q,i,s)\) for a computable
predicate \(R\). The conditions on a pair \((X,Y)\) are
\begin{equation}\label{eq:conditions}
 \begin{aligned}
 X&=F\quad(F\subseteq\PP\text{ finite}),\quad\text{or}\quad
 X=\Ch\setminus S\quad(S\subseteq\PP\text{ c.e.}),\\
 &X\subseteq Y\subseteq\Ch,\qquad Y\text{ is }\Sigma^0_2 .
 \end{aligned}
\end{equation}

\begin{theorem}\label{thm:skew}
Fix \(n\ge1\). A pair \((X,Y)\) occurs as
\((\FSC_n(N),\FSC(N))\) for a finite matroid if and only if
\eqref{eq:conditions} holds. For every \(B\ge n\) one can
effectively construct a simple \(3\)-connected realization with
no multilinear representation over a field and the following properties.
\begin{enumerate}
\item\label{it:higherfolds} If \(n\ge2\), then \(N\in\class_1\)
has a graphic quotient simplifying to \(M(K_4)\) and all but
three points in a plane. Moreover,
\(\SC(N)=\varnothing\) and \(\FSC_j(N)=X\) for \(2\le j\le B\).
\item\label{it:firstfold} If \(n=1\), then
\(N\in\class_2\setminus\class_1\) has all but four points in a
plane and \(\FSC_j(N)=X\) for \(1\le j\le B\).
\end{enumerate}
\end{theorem}

The input specifies \(B\), which alternative for \(X\) holds,
the corresponding finite list \(F\) or an enumerator of \(S\),
and a program for the predicate defining \(Y\). For example,
\(X=\varnothing\) and \(Y=\PP\) give a matroid admitting every
prime and omitting zero even when the fold may vary. Each fixed
fold then admits only finitely many primes.

\subsection{Two and three expanded classes}
The two representation problems are linked by
Corollary~\ref{cor:twochar}. If \(N\in\class_1\) is representable
over \(\R\) but not over \(\Q\), then
\[
 \chi_{\rm lin}(N)=\SC(N)=\FSC_n(N)=\FSC(N)\quad(n\ge1).
\]
Indeed, after simplification every rank-three binary quotient
\(Q\) of such an \(N\) is loopless and simplifies to the Fano
plane \(F_7\). Exactly two parallel classes of \(Q\) have rank
two in \(N\) (Theorem~\ref{thm:upper}). We call these classes
\emph{expanded}. Theorem~\ref{thm:twoskew} gives the displayed
equalities whenever there are exactly two expanded classes.

We can compare two and three expanded classes while keeping the
simplified quotient fixed. Let \(N\) be simple of rank four with
a loopless quotient \(Q\) simplifying to \(F_7\). Assume that the
expanded classes are indexed by two or three points on a single
Fano line. First consider the case in which the four points
outside its preimage are independent.

With two expanded classes, every nonempty union in \eqref{eq:union}
occurs as \(\Sp(N)\) (Theorem~\ref{thm:union}). Fixing the slope
of the projection between the lines leaves linear equations. In a
folded representation the slope becomes an operator, but the
equations still permit descent to a field of the same characteristic.

With three expanded classes, the fields \(K_i\) in \eqref{eq:union}
can always be taken cyclotomic (Lemma~\ref{lem:many}). In particular,
real representability implies rational representability. Over division
rings the three lines can encode group multiplication. For each
\(n\ge2\), among \(3\)-connected examples with no multilinear
representation, the pairs \((\FSC_n,\FSC)\) are precisely those
satisfying \eqref{eq:conditions} and \(2\notin Y\)
(Theorem~\ref{thm:fano3}). In characteristic two any folded skew
representation in this geometry gives a field representation.

If the four exterior points are coplanar, descent still holds for
two expanded classes. With three expanded classes only characteristic
two is possible (Corollary~\ref{cor:coplanar}).

\subsection{Computability}
A \(\Sigma^0_3\) predicate has quantifiers
\(\exists i\,\forall j\,\exists k\) followed by a computable predicate.
The class \(\Pi^0_3\) consists of their complements.

\begin{theorem}\label{thm:complexity}
There exists an infinite computable set \(T\) of odd primes such
that every c.e.\ \(W\subseteq T\) gives a simple \(3\)-connected
\(N\in\class_1\) with a graphic quotient simplifying to \(M(K_4)\)
and
\[
            \FSC_n(N)=\{0\}\cup(T\setminus W)\qquad(n\ge1).
\]
For either input class \(\class_1\) or \(\class_2\setminus\class_1\)
the following decision problems have the indicated completeness
under computable many-one reductions. Here \(\mathcal X\) is
\(\SC\), any fixed \(\FSC_n\), or \(\FSC\).
\begin{enumerate}
\item For a fixed finite \(C\subseteq\PP\), asking whether
\(\mathcal X(N)\) contains a prime outside \(C\) is
\(\Sigma^0_2\)-complete.
\item Finiteness of \(\mathcal X(N)\cap\PP\) is \(\Sigma^0_3\)-complete,
and infinitude is \(\Pi^0_3\)-complete.
\item For fixed \(q\in\Ch\), both \(q\in\FSC(N)\) and
\(\FSC(N)\ne\varnothing\) are \(\Sigma^0_2\)-complete.
\end{enumerate}
All hardness results hold for simple \(3\)-connected matroids with
no multilinear representation. In (i) and (ii) we may also require
\(0\in\SC(N)\).
\end{theorem}

Choosing a noncomputable c.e.\ subset \(W\) of \(T\) in
Theorem~\ref{thm:complexity} gives a single matroid in \(\class_1\)
with noncomputable \(\SC\). A full classification at fold one within this
class remains open.

\subsection{Related work and structure of the proof}
Mac Lane \cite{MacLane} encoded algebraic numbers by incidences.
For Mn\"ev's universality theorem \cite{Mnev} we use Cartwright's
scheme-theoretic version \cite[Theorem~5.3]{Cartwright} for affine
schemes of finite type over \(\Z\). Sturmfels \cite[p.~121]{Sturmfels}
proved that deciding rational representability is equivalent to
deciding \(\mathrm{H10}(\Q)\).

For field representations, Rado and V\'amos \cite{Rado,Vamos}
proved that omitting characteristic zero forces finiteness, and
admitting it forces cofiniteness. Kahn \cite{K} realized the finite
sets of primes and Reid \cite{Reid} the cofinite sets containing zero
(see \cite[pp.~101--102]{BK}). These realizations can be chosen
with equal linear and skew characteristic sets
\cite[Proposition~2.5]{BG}. Evans and Hrushovski \cite[\S3.4]{EH}
gave a matroid with skew characteristic set \(\{0\}\).
For simultaneous realizations of finite or cofinite linear and
algebraic characteristic sets, see Cartwright and Varghese
\cite[Theorem~1]{CV}.

The coefficient ring matters even when the fold may vary.
For fields, the preprint \cite[Theorem~1.1]{Hex} gives precisely
the c.e.\ sets of primes and the cofinite sets containing zero.
For division rings, Theorem~\ref{thm:skew}(i) gives all
\(\Sigma^0_2\) sets, already with a rank-three graphic quotient.
Our proof uses the group equations of Section~\ref{sec:compression}
and is independent of that preprint.

K\"uhne and Yashfe \cite{KY} proved undecidability of multilinear
representability over fields. K\"uhne, Pendavingh and Yashfe
\cite[Theorems~4.1 and~6.1]{KPY} proved undecidability of skew
representability and separated it from multilinear representability.
B\'erczi et al.\
\cite[\S8, Question~3]{BG} asked whether skew representability
in a prescribed cofinite set of primes is co-c.e.
Theorem~\ref{thm:complexity}(i) gives a negative answer.

Sections~\ref{sec:reduction}--\ref{sec:alg} prove
Theorems~\ref{thm:main} and~\ref{thm:decision}.
Section~\ref{sec:binary} returns to the projection of
Section~\ref{sec:two} and proves descent over division rings.
It also gives the necessary conditions in Theorem~\ref{thm:skew}.
Section~\ref{sec:compression} encodes group equations on three lines.
Sections~\ref{sec:filters} and~\ref{sec:addition} use these equations
to prove parts (i) and (ii) of Theorem~\ref{thm:skew}, respectively.
Section~\ref{sec:geometry} compares the two geometries with the
simplified quotient fixed. Section~\ref{sec:decisions} proves
Theorem~\ref{thm:complexity}.

\section{Binary quotients and rational descent}\label{sec:reduction}
We first reduce the field problem to the parallel classes of a
rank-three binary quotient. A proper restriction of the Fano plane
leads to gain representations. For the full Fano plane the geometry
depends on how many classes span lines in the lift.

For matroids $N,Q$ on the same set, $N\onto Q$ if and only if
$r_N-r_Q$ is nondecreasing under inclusion. Indeed, the flat
condition implies that adding a point cannot increase $r_Q$
unless it increases $r_N$. Conversely, if $r_N-r_Q$ is
nondecreasing, adding any point outside a flat of $Q$ increases
$r_N$, so the flat is also a flat of $N$. For an elementary
quotient the rank difference takes only the values zero and one.

Every loop of \(N\) is a loop of \(Q\). Each parallel class of \(N\)
is contained in a parallel class of \(Q\) or in its loop set.
Restricting both matroids to a
simplification of $N$ therefore preserves their ranks. We may
restore the same loops and parallel copies on both sides without
changing the fields of representation of $N$.

\subsection{Graphic quotients}

For $x=(x_1,\ldots,x_m)$ with nonzero entries and $u\in\Z^m$,
write $x^u=\prod_j x_j^{u_j}$. Consider finite systems of signed
monomial conditions $x^u=(-1)^e$ or $x^u\ne(-1)^e$,
where $e\in\{0,1\}$.

\begin{lemma}\label{lem:torus}
The characteristic-zero fields admitting a solution of such a finite
system form a finite union of classes $\E(\Q(\zeta_k))$, where
$\zeta_k$ denotes a primitive $k$th root of unity. Existence over $\R$
is equivalent to existence over $\Q$, and can be decided in polynomial
time for explicit exponent vectors.
\end{lemma}
\begin{proof}
Form the finitely generated abelian group on the variables and a symbol
$s$ of order dividing two, imposing the equations as relations with
$s$ standing for $-1$. Mark the elements required to be nonidentity,
including $s$. For a homomorphism into $F^\times$, the torsion image
is cyclic of order dividing the torsion exponent. For each possible
cyclic image of order $k$ keeping the marked torsion elements nontrivial,
one needs a primitive $k$th root. This suffices, since the free
generators can be sent to distinct positive rational primes. A
nontrivial image of $s$ necessarily equals $-1$.

Over $\R$ take signs and logarithms of absolute values. The equations
give systems over $\F_2$ and $\Q$, respectively, with the latter
homogeneous and interpreted over $\R$. An excluded equality whose
exponent vector lies in the rational row span of the equations gives
a sign constraint. All other excluded equalities can be avoided
simultaneously by taking logarithms off finitely many proper
hyperplanes. The two linear systems give the stated test.
\end{proof}

\begin{proposition}\label{prop:graphic}
If $N$ is an elementary lift of a graphic matroid, then $\Sp(N)$
is a finite union of cyclotomic field conditions. In particular,
real representability implies rational representability.
\end{proposition}
\begin{proof}
Elementary lifts of graphic matroids are called lifted-graphic.
Together with graphic matroids they form a minor-closed class,
since deleting or contracting the same element on both sides of an
elementary quotient leaves a quotient of rank difference at most one.

Decompose \(N\) into connected components. Each component with
at least three elements is obtained by \(2\)-sums from \(3\)-connected
minors, circuits and cocircuits \cite[Theorem~8.3.10]{Oxley}.
Components on at most two elements are rationally representable.
Every representation of $N$ induces one of each piece, since the
pieces are minors. Conversely, take direct sums for the components.
For a $2$-sum, identify the two one-dimensional spans of the
basepoint in the direct sum and delete the basepoint. Dependences
using both summands arise precisely by cancelling the basepoint
coefficient. Graphic pieces, circuits, cocircuits and pieces of
rank at most two all have rational representations.

To see how a biased graph enters, let a piece be an elementary
lift of \(M(G)\). Declare a cycle of \(G\) balanced if it is dependent
in the lift. On any edge set the two ranks agree precisely when
all its cycles are balanced. Indeed, an unbalanced cycle already
gives rank difference one. In the other direction, take a spanning
forest of the edge set. Each edge outside the forest lies in its
closure in the lift, by the fundamental cycle of that edge.
In a theta graph any two of its cycles can be taken as fundamental
cycles for one spanning tree. Thus balance of two implies balance
of the third. This gives a biased graph and the lift rank formula
of Zaslavsky \cite[Theorem~3.1]{Zas}.

For a $3$-connected piece of higher rank use the canonical
representation theorem of Funk, Pivotto and Slilaty~\cite[Theorem~2]{FPS}.
Each representation is projectively equivalent to a canonical
lift or frame matrix of an appropriate biased graph. There are only finitely many choices on the prescribed edge set
after isolated vertices are removed. In a gain representation a
cycle is balanced precisely when the sum
of the gains, or their product, taken around the oriented cycle
is the group identity. Traversing an edge backwards inverts its gain.

Once the balanced cycles are fixed, the corresponding lift or
frame matroid is determined. Retain only the choices giving the
prescribed piece. In the additive case the cycle conditions are
rational linear equations and nonvanishings, so any solution in
characteristic zero yields one over $\Q$ by avoiding finitely many
proper subspaces. In the multiplicative case they are signed
monomial conditions, to which Lemma~\ref{lem:torus} applies.
Intersecting cyclotomic conditions amounts to taking least common
multiples of the orders of the roots of unity.
\end{proof}

\subsection{Lines over the points of the Fano plane}

Fix a binary rank-three quotient $Q$ of a simple rank-four $N$.
Its simplification is a restriction of the Fano plane $F_7$.
We call $Q$ a \emph{Fano quotient} if $\si(Q)=F_7$.
Every proper restriction is graphic, since $F_7\setminus e$ is
the cycle matroid of $K_4$. One can restore parallel copies and
loops by parallel edges and loops in the graph.

Assume now that $\si(Q)=F_7$. A loop $e$ of $Q$ would give
$r_N-r_Q=1$ on every set containing $e$, hence
$N/e=Q\setminus e$ by the contraction rank formula. This is
impossible in characteristic zero. Indeed, in a projective
representation of $F_7$ a four-point cap is a quadrangle whose
three diagonal points are collinear. Normalizing the quadrangle
to the coordinate points and $(1,1,1)$ gives diagonal points
$(1,1,0),(1,0,1),(0,1,1)$ of determinant $-2$. Thus if
$\Sp(N)\ne\varnothing$ we have seven
point classes $P_v$, indexed by the nonzero vectors of $\F_2^3$.
Each is a flat of $N$ of rank one or two. We call the latter
classes \emph{expanded} and the projective lines they span in a
representation their \emph{carriers}. A rank-one class is a
singleton.

The union over any Fano line is a flat of rank at most three in $N$,
and of rank exactly three if it contains an expanded class. Thus
the carriers are distinct and pairwise intersecting, and their
pairwise intersections are unlabelled. Such lines are coplanar
or concurrent. Indeed, a third line leaving the plane of two
intersecting lines must pass through their intersection, and any
line meeting all three must pass through that point.
If all the carriers are coplanar and there are at least two, their
indices lie on one Fano line. The two classes span the plane, and
the full preimage of the Fano line through their indices is a flat
of the same rank. These observations also apply to proper Fano
restrictions when $Q$ is loopless.

\begin{lemma}\label{lem:many}
If $\si(Q)=F_7$ and at least three classes are expanded, then
$\Sp(N)$ is a finite union of classes $\E(\Q(\zeta_m))$.
\end{lemma}
\begin{proof}
If $\Sp(N)$ is empty there is nothing to prove. Fix a
characteristic-zero realization. The indices of the expanded
classes have rank three or two in $F_7$.

Suppose first that three expanded indices are independent and
name them $1,2,3$. Denote their sums
by $12,13,23,123$. The three carriers are noncoplanar by the preceding flat
argument, hence concurrent at a point $o$. No label represents
$o$, since it would lie in two disjoint flats. Project from $o$. Each class has
one image $p_v$, and $p_1,p_2,p_3$ are independent. No point outside
$P_i$ projects to $p_i$ for $i=1,2,3$ since $P_i$ is a flat.
The planes over the Fano lines containing one of these three classes
give
\[
 p_{ij}\in p_i p_j,\qquad
 p_{123}\in p_1p_{23}\cap p_2p_{13}\cap p_3p_{12}.
\]
Taking $p_1,p_2,p_3$ as the coordinate points, all coordinates
of $p_{123}$ are nonzero, since $p_{ij}$ is neither endpoint.
Scale to $p_{123}=(1,1,1)$. The three $p_{ij}$ now have ones at
$i,j$ and zero elsewhere. None of $P_{12},P_{13},P_{23}$ can be
expanded. Otherwise the plane over the Fano line $\{12,13,23\}$
would contain $o$, making the three projected points collinear,
whereas their determinant is $\pm2$. Thus at most four classes
are expanded, and in the case of four their indices form a cap.
The seven projected points have rational coordinates, although
they do not represent $F_7$. The last row of the matrix is free
before the basis tests are imposed.
Each maximal minor is linear in that row. The nonbases give a
rational linear subspace. A representation over any extension
field shows that none of the basis forms vanishes identically
on this subspace. Over $\Q$ we can avoid all their kernels at once.

Otherwise exactly three indices on a Fano line are expanded. Write
$H$ for their plane and $p_1,\ldots,p_4$ for the four exterior
points. Any three of the latter are independent in $Q$. The
three perfect matchings of their indices correspond to the
three carriers. The intersection of $p_i p_j$ with $H$ belongs
to the assigned carrier by the flat over the corresponding Fano line.

The exterior points are independent. Otherwise they form a
quadrangle in a plane $K$, and for each matching its two edges
meet $K\cap H$ at the same point. Indeed, distinct intersections
would make the assigned carrier equal to $K\cap H$, so that the
flat consisting of the class and one edge would contain the other
edge. This would put the three diagonal points of a quadrangle on
one line. In coordinates with vertices the three coordinate points
and $(1,1,1)$, the three diagonal points have determinant $\pm2$.

Take $p_i=e_i$ and scale so that $H$ has equation $\sum z_i=0$.
The six edge intersections are $[e_i-e_j]$. Each carrier joins
the two intersections of its matching. In the basis
\[
 u=(1,-1,1,-1)^t,\qquad v=(1,1,-1,-1)^t,\qquad w=(1,-1,-1,1)^t
\]
of the vector space of $H$, these three lines are the coordinate
sides of a triangle. Their vertices are unlabelled and all six
intersections have side parameter $1$ or $-1$. Dependence of
three points on distinct sides, in the cyclic parametrization
$(1,x,0),(0,1,y),(z,0,1)$, means $xyz=-1$.
With two points on one side the only variable test is equality
of parameters.

With one exterior point, dependence of a four-set tests collinearity
in $H$. With two, it tests collinearity with the edge intersection.
With three, it tests membership in the line through the intersections
of two edges of that triple. All these conditions are signed monomial
tests or constants. Lemma~\ref{lem:torus} proves the claim.
\end{proof}

\subsection{At most one expanded class}\label{sec:one}
For a Fano quotient we have dealt with three or more expanded
classes. At the other extreme, zero or one expanded class gives
descent all the way to \(\Q\). This leaves the case of exactly two
expanded classes for Section~\ref{sec:two}.

\begin{proposition}\label{prop:one}
Let $N$ be a simple rank-four matroid with a loopless binary
rank-three quotient $Q$ whose simplification is $F_7$.
Suppose that at most one parallel class of $Q$ has rank two in $N$.
If $N$ is representable over a field of characteristic zero, then
it is representable over $\Q$.
\end{proposition}

\begin{proof}
Fix a representation over a field $F$ of characteristic zero.
On a rational linear space, finitely many polynomials over $\Q$
that are simultaneously nonzero at an $F$-point are also
simultaneously nonzero at some rational point. In rational
coordinates their product is a nonzero polynomial, and $\Q$
is infinite.

\smallskip
\noindent\emph{No carrier.}
Here $N$ has seven elements, so its dual has rank three.
After simplification we have at most seven points in the projective
plane. We can successively remove a point on at most two lines
containing three or more of the remaining points. Otherwise each
point would have at least six neighbours on such lines, forcing
seven points with every pair in a unique triple. This is the Fano
plane, which is not representable in characteristic zero.

Reinsert the points in reverse order. Use a free vector for a
point on no prescribed line and a linear combination of two
earlier vectors for a point on one prescribed line. For two
prescribed lines, use the cross product of their equations, each
equation itself obtained by a cross product. These formulas are
polynomial in the free coordinates and coefficients. At the
original realization they recover the points up to scaling.
Require all constructed vectors to be nonzero, all distinct
points to remain distinct, all prescribed pairs of lines to
remain distinct, and all originally independent triples to remain
independent. Each requirement can be met by keeping a suitable
minor nonzero. Every dependent triple is enforced when its last
point is inserted. The observation gives a rational realization.
Restoring loops and parallel elements and taking duals proves the
claim.

\smallskip
\noindent\emph{One carrier.}
Write $L$ for the unique class of rank two and $U$ for its
two-dimensional vector span. The three Fano lines through the
index of $L$ pair off the other six points. In the quotient by $U$
each pair gives one projective point, and these three points are
distinct, since the union of $L$ with each pair is a rank-three
flat. Label the two members of each pair by $0,1$ so that the
four Fano lines avoiding $L$ are the even transversals. Indeed,
identifying the indices with the nonzero vectors of $\mathbb F_2^3$,
the indices in a pair differ by the index of $L$. Choose the
zero-labelled transversal to have sum zero.

The three distinct directions in the quotient by $U$ can be
represented by two basis vectors and the negative of their sum.
Choose the first two zero-labelled vectors as lifts of that basis.
Scaling each column to have its assigned image gives
\[
 x_1^0=e_3,\qquad x_2^0=e_4,\qquad
 x_3^0=-e_3-e_4+h,\qquad x_i^1=x_i^0+d_i,
\]
where $U=\langle e_1,e_2\rangle$, $h\in U$ and $0\ne d_i\in U$.
For $\epsilon\in\{0,1\}^3$ put
\[
 t_\epsilon=\sum_{i=1}^3x_i^{\epsilon_i}
            =h+\sum_{i=1}^3\epsilon_i d_i.
\]
The span of a transversal meets $U$ in $\langle t_\epsilon\rangle$.
For even $\epsilon$ the transversal is a flat. Hence if
$t_\epsilon\ne0$, its direction differs from every direction
represented on $L$ and from all three $[d_i]$. Indeed, equality
with $[d_i]$ would put the other point of pair $i$ in the
transversal's span. An odd $t_\epsilon$ cannot vanish, since
flipping its $i$th bit would then give a nonzero even vector
$\pm d_i$. In fact, for odd $\epsilon$,
\begin{equation}\label{eq:odd-direction}
 [t_\epsilon]=[d_i]\quad\Longleftrightarrow\quad
 t_{\epsilon^{(i)}}=0,
\end{equation}
where $\epsilon^{(i)}$ denotes the result of flipping bit $i$.

These data control the four-column determinants. Write $[v,w]_U$
for a determinant in $U$. A set with at least three points on $L$
is dependent. With two such points, it is a basis precisely when
the remaining points come from different pairs. For the other
sets the following entries must be nonzero for a basis, with
$p$ a vector on $L$.
\[
\begin{array}{ll}
 \text{Four points} & \text{Determinant up to sign}\\ \hline
 p,\ \text{pair }i,\ \text{one point of pair }j\ne i & [p,d_i]_U\\
 p,\ \text{transversal }\epsilon & [p,t_\epsilon]_U\\
 \text{pairs }i,j\ (i\ne j) & [d_i,d_j]_U\\
 \text{pair }i,\ \text{one point of each other pair}
       & [d_i,t_\epsilon]_U
\end{array}
\]
In the last row either contained transversal may be used. The
formulas follow by subtracting the two columns of any full pair
and summing the columns of any transversal. In particular a zero
even vector forces dependence with every $p$.

Write
\[
 (u_1,u_2,u_3,u_4)=(t_{100},t_{010},t_{001},t_{111}),
 \qquad z_j=\tfrac12\sum_{k=1}^4u_k-u_j .
\]
The $z_j$ are the even vectors indexed by the complementary
transversals. The odd vectors are free coordinates, since
\[
 h=(u_1+u_2+u_3-u_4)/2,\qquad d_i=u_i-h\quad(1\le i\le3).
\]
The determinant table now reduces the problem to preserving
which $z_j$ vanish and which directions coincide within each of
the two lists $([u_j])$ and $([d_i])$.
We impose all original nonvanishings among these vectors as open
conditions. In particular, any $z_j$ originally nonzero must stay
nonzero and avoid every direction of an odd vector originally
represented on $L$. We also keep each originally nonzero
$[z_j,d_i]_U$ nonzero. Neighbouring even and odd vectors differ
by $\pm d_i$, so \eqref{eq:odd-direction} continues to determine
the coincidences between the two lists.

Suppose first that no $z_j$ vanishes. If the three $[d_i]$ are
distinct, write each $u_j$ as a scalar multiple of a free vector,
using one vector for each distinct direction. All remaining
conditions are open. If two $d_i$ are parallel, renumber the pairs
and take $d_1,d_2$ horizontal. By~\eqref{eq:odd-direction} no $u_j$
is horizontal. Write $u_j=y_j(s_{[j]},1)$, using one slope parameter
for each group of parallel $u_j$. The equations making $d_1,d_2$
horizontal are exactly $y_1=y_2$ and $y_3=y_4$. If $d_3$ is
horizontal as well, impose $y_1=y_3$ also. Thus in each case
the parameters satisfy rational linear equations and polynomial
nonvanishing conditions.

Finally suppose $z_i=0$. Then $u_i=\sum_{j\ne i}u_j$, and
$z_j=u_i-u_j$ for $j\ne i$. The three odd vectors obtained by flipping one bit of the
transversal for $z_i$ are
exactly the $u_j$ with $j\ne i$, and these are the three $d_k$
up to signs and permutation. If the four odd vectors have at most
three directions, a projective transformation of the line of
directions sends them to rational directions. Membership in each
specified direction, the relation for $u_i$, and the equalities
$u_j=u_i$ required by the other zeros are linear. If all four
directions are distinct, take the three $u_j$ with $j\ne i$
freely and define $u_i$ by their sum. The remaining conditions
are open in both cases.

All the prescribed open conditions hold at the original
solution in these parameters. We may therefore choose all six
outside points over $\Q$.
For a point of $L$ whose direction occurs in either list, use
the corresponding rational direction. Choose the remaining points
on $L$ successively outside the finite set of used directions and
the directions of the nonzero $t_\epsilon$ and $d_i$.
The determinant table gives precisely the prescribed bases.
\end{proof}

\section{Projection between two lines}\label{sec:two}

The Fano line through the indices of the two expanded classes
has a third point whose preimage is a singleton. Projection from
this singleton maps one carrier to the other. Once its slope
is fixed, the remaining equations are linear.
The same projection, with an endomorphism in
place of the slope, will give the descent theorem for division
rings in Section~\ref{sec:binary}.

\subsection{Coordinates and projection}

Work in characteristic zero. Let $N$ be simple of rank four
with a loopless Fano quotient $Q$ having exactly two expanded
classes. Denote the seven classes by
\[
             A,\ B,\ \{q\},\ \{p_1\},\ldots,\{p_4\}.
\]
The Fano line through $A,B$ contains $q$. The other six lines
correspond to the three matchings of the four exterior indices,
\[
         A:12,34,\qquad B:13,24,\qquad q:14,23 .
\]
For example, $12$ in the first matching means that
$A\cup\{p_1,p_2\}$ is a flat. Put $m=|A|$ and $\ell=|B|$.
Any three exterior points are independent in $Q$, hence in $N$.
The bound on the degree of the slope differs by one according as
the four exterior points are independent or coplanar.

\begin{lemma}\label{lem:normal}
In any characteristic-zero representation the plane $H$ spanned
by $A\cup B$ has a vector basis $u,v,w$ in which the columns
in the plane can be written as
\begin{equation}\label{eq:normal}
 A(x_i)=u+x_iw,\qquad B(y_j)=v+y_jw,\qquad q=-au+v+bw,
 \qquad a\ne0.
\end{equation}
Let $f(x)=ax+b$. We use homogeneous coordinates up to nonzero
column scalings. The intersection of the line $p_ip_j$ with $H$
is called the anchor of the edge $ij$.
\begin{enumerate}
\item If the exterior points are independent, take $p_i=e_i$,
$H:\sum z_i=0$ and
\[
 u=(1,-1,1,-1)^t,\qquad v=(1,1,-1,-1)^t,\qquad
 w=(1,-1,-1,1)^t .
\]
The anchors of $12,34,13,24$ are $A(1),A(-1),B(1),B(-1)$.
\item If the exterior points are coplanar, take a basis $r,u,v,w$
of the ambient vector space and use
$p_1=r,\ p_2=r+u,\ p_3=r+v,\ p_4=r+u+v$.
The first four anchors are $A(0),A(0),B(0),B(0)$, respectively.
\end{enumerate}
In both cases the anchors of $14$ and $23$ are $[u+v]$ and
$[v-u]$, respectively. The matroid $N$ determines the following relations.
\begin{equation}\label{eq:dictionary}
\begin{array}{ll}
 \{A(x),B(y),p_2,p_3\}\text{ dependent} &\Longleftrightarrow y=x,\\
 \{A(x),B(y),p_1,p_4\}\text{ dependent} &\Longleftrightarrow y=-x,\\
 A(x), B(y),q\text{ collinear} &\Longleftrightarrow y=f(x).
\end{array}
\end{equation}
In the last relation one may replace one carrier point by an anchor on
its carrier, using dependence of the two other points and the two
endpoints of the edge.
\end{lemma}
\begin{proof}
The two carriers span $H$ and meet at an unlabelled point $[w]$.
Their union with $q$ spans a flat excluding all four $p_i$.
The two edges of each of the first two matchings have their
anchors on the corresponding carrier. In case (i) diagonal scaling
makes the equation of $H$ the one displayed. Each anchor is then
$[e_i-e_j]$, giving the asserted lines and coordinates.

In case (ii) the four exterior points form a quadrangle in a plane
$K$. As in Lemma~\ref{lem:many}, the two edges of each of the first
two matchings have a common point on $D=K\cap H$. Neither carrier
equals $D$, so their intersection is off $D$. With $D$ at infinity
in $K$ the four points form a parallelogram, giving the stated basis.
Moreover $q\notin D$. Otherwise one of $14,23$ would have an anchor
different from $q$ and its endpoints together with $q$ would span
$K$, contrary to flatness. In particular $b\ne0$ in this case.

In either basis the finiteness of all parameters follows from the
absence of labels at $[w]$, and $q$ lies on neither carrier.
The first two relations follow from the last two anchors, since
$B(y)\mp A(x)=v\mp u+(y\mp x)w$. For the third,
$B(y)-q=au+(y-b)w$. In the version with an anchor the span of the
outside pair meets the vector space of $H$ in exactly the anchor
direction. This proves all the tests.
\end{proof}

\subsection{The equations of the representation}

For a linear system $Lv=0$, a \emph{test row} $u$ imposes
the additional condition $uv\ne0$.

\begin{proposition}\label{prop:eliminate}
Let $L(T)$ and a finite set of test rows have entries in $\Q[T]$.
Call a specialization feasible if there is a vector $v$ with
$Lv=0$ and $uv\ne0$ for every test row $u$. At a parameter in
an infinite field of characteristic zero this holds precisely when
every test increases the rank of the specialized equation matrix upon
adjoining the row. If the system is feasible over $\Q(T)$, all but
finitely many rational specializations are feasible. Otherwise every
feasible parameter in characteristic zero lowers the rank of $L$ from
its rank over $\Q(T)$.
\end{proposition}
\begin{proof}
A test vanishes on the entire kernel exactly when it belongs
to the row space. The kernel cannot be covered by finitely many proper subspaces.
A generic solution can be specialized away from its poles and the
zeros of its test values. If a row fails generically and $L$ has
generic rank $g$, all $(g+1)$-minors of the augmented matrix vanish
identically, so the row cannot succeed at rank $g$.
The argument works for rational functions away from their poles.
At any feasible parameter $a$ the solution can be chosen over
$\Q(a)$, since extension of scalars does not change ranks and
$\Q(a)$ is infinite.
\end{proof}

For fixed $a\ne0$, each maximal minor in~\eqref{eq:normal} is
affine linear in $(x_i,y_j,b)$, since all variable terms in the
columns are multiples of $w$. At $a=\pm1$ the point $q$ may
coincide with an anchor. In these cases we use the full determinants
and solve the resulting system by rational linear algebra.

Suppose $a\ne0,\pm1$. The point $q$ is then distinct from the
anchors of $14$ and $23$. Hence both $\{q,p_1,p_4\}$ and
$\{q,p_2,p_3\}$ must have rank three. If either triple has smaller
rank in $N$, discard this case. The same applies if a constant
determinant contradicts the prescribed basis list.
Otherwise replace $a$ by $T$ and homogenize with a variable $h$.
Let $L(T)$ be the matrix of the nonbasis equations, with columns
indexed by $x_i,y_j,b,h$. The test rows require the basis
determinants and $h$ to be nonzero. Division by $h$ recovers
the affine parameters.

\begin{lemma}\label{lem:rows}
Apart from constant conditions, the equations on the chart
$a\notin\{0,1,-1\}$ can be taken from
\begin{equation}\label{eq:rows}
 x_i=s,\quad y_j=s,\quad y_j=\pm x_i,\quad
 y_j=ax_i+b,\quad y_j=as+b,\quad s=ax_i+b ,
\end{equation}
in affine coordinates, where $s\in\{1,-1\}$ in case (i) and $s=0$
in case (ii). The tests have coefficients of bounded degree and
bounded integral height in $a$ and involve at most two carrier
parameters each. In the homogenized equation matrix only columns
for the $x_i$ and possibly $h$ involve $a$, and the $h$ column
does not involve $a$ in case (ii).
\end{lemma}
\begin{proof}
Require distinct parameters on each carrier. Four interior columns
are dependent. With three interior columns, the only variable test
besides distinctness is collinearity of $A(x),B(y),q$. With two
interior columns we test collinearity with the appropriate anchor.
For an anchor on $A$ or $B$, this tests coincidence with the anchor
or the last line of~\eqref{eq:dictionary} with one endpoint fixed,
unless it is constant. For edges $14,23$ and a point on each
carrier the test is $y=\pm x$.

The triples $\{q,p_1,p_4\}$ and $\{q,p_2,p_3\}$ are flats, being
preimages of Fano lines. Both have rank three by the preliminary
test. Adjoining any other label therefore gives a basis, so every
determinant containing either triple is required to be nonzero.
In particular, in case (i) all four coordinates of $q$ are nonzero,
since each exterior triple contains one of these two edges.

With one interior point and three exterior points, case (i) tests
vanishing of a coordinate and case (ii) tests membership in $D$.
For $q$ these are nonvanishings as just proved and by
Lemma~\ref{lem:normal}. For other points the tests are coincidences
with the specified parameters $s$. Four exterior columns give a
constant. These exhaust the determinants. In particular,
the $ay_j$ terms from the last matching occur only
in nonvanishings. For instance the anchor $[u+v]$ and $B(y_j),q$
are collinear exactly when $(1+a)y_j=b$, which would place
$B(y_j)$ in the forbidden plane.
An equation for two points on the second carrier and $q$ would
require $a(y_i-y_j)=0$, which is impossible by simplicity. Tests for $a\ne0,\pm1$
may be multiplied by $h$. The coefficient assertions follow directly
from the two coordinate matrices.
\end{proof}

\subsection{The degree of a representation field}
Whenever a number field contained in \(\R\) represents \(N\), let
\(\delta(N)\) be the least degree of such a field. The next theorem
shows that this minimum exists for every real-representable
\(N\in\class_1\).

\begin{theorem}\label{thm:upper}
Let $N\in\class_1$ be real-representable but not rationally
representable. After simplification, every rank-three binary
quotient is loopless, simplifies to $F_7$, and has exactly two
expanded classes. Let $m,\ell$ be their sizes and $O$ the four
points outside the preimage of the Fano line through their indices.
Then $\Sp(N)=\bigcup_i\E(K_i)$ for a finite list of number fields
satisfying
\begin{equation}\label{eq:degree}
 \sum_i[K_i:\Q]\le
 \begin{cases}
     \min(m,\ell)+1 &\text{if }r_N(O)=4,\\
     \min(m,\ell)   &\text{if }r_N(O)=3.
 \end{cases}
\end{equation}
In particular $\delta(N)\le\lfloor(|E(N)|-3)/2\rfloor$.
\end{theorem}

\begin{proof}
The assertion on the quotient follows from Proposition~\ref{prop:graphic},
Lemma~\ref{lem:many} and Proposition~\ref{prop:one}, since a cyclotomic
field with a real embedding is $\Q$. A rational value of $a$ cannot
be feasible even over an extension field, by the fixed-parameter
linear test. Nor is the system feasible over $\Q(T)$.
Take a nonzero minor of generic rank of its equation matrix.
By Proposition~\ref{prop:eliminate} this polynomial vanishes at
every feasible parameter. By Lemma~\ref{lem:rows} and multilinearity
in the columns, its degree is at most $m+1$ in case (i), and $m$
in case (ii). Start with the smaller carrier as $A$, interchanging
the two outside axes if necessary. The exchange replaces $f$ by
$f^{-1}$ and $a$ by $1/a$.

Factor the minor over $\Q$. For each distinct irreducible factor
test feasibility at the residue class of $T$ in the associated
number field. Retain the field precisely when the test succeeds.
Ranks are unchanged by field extension, proving the description
and~\eqref{eq:degree}. At least one retained field embeds in $\R$.
Since $|E(N)|\ge m+\ell+5$, the bound on $\delta(N)$ follows.
\end{proof}

For a fixed quotient with two carriers the same argument applies
even if $N$ has no real representation. Feasibility at $a=1$ or
$-1$, or over $\Q(T)$, gives a rational representation. Otherwise
the feasible irreducible factors give the field list, which may be
empty. This proves the necessity in Theorem~\ref{thm:main}.

\section{Fields of representation}\label{sec:union}
We now prove the converse in Theorem~\ref{thm:main}. We must
realize an entire union of field conditions by one labelled
matroid. We first identify a family of configurations whose bases
can be read off from the three relations in \eqref{eq:dictionary}.
We then prescribe two equations for the slope with a specified
greatest common divisor.

\subsection{Constructing the matroid from its parameters}

Work over a field of characteristic zero and use the coordinates
of Lemma~\ref{lem:normal}(i), with independent exterior points.
For finite sets $X,Y$ of size at least two write $N(a,b;X,Y)$ for
the matrix matroid of~\eqref{eq:normal} with parameters $x\in X$,
$y\in Y$ and the four coordinate columns. The two sets label
different classes, even when they coincide numerically.

\begin{lemma}\label{lem:template}
Suppose $a\ne0,\pm1$ and all four coordinates of $q$ are nonzero.
Put $c=b/(a+1)$ and $h_0=b/(1-a)$. Assume
\[
 X\cap\{1,-1,-c,h_0\}=\varnothing,\qquad
 Y\cap\{1,-1,c,h_0\}=\varnothing .
\]
Then $N(a,b;X,Y)$ is simple, $3$-connected and belongs to $\class_1$
with the specified Fano quotient. It also has a graphic and cographic
rank-two quotient. Its labelled bases are determined by the relations
$y=x$, $y=-x$, $y=f(x)$, including the tests $f(\pm1)=y$
and $f(x)=\pm1$ with an exterior anchor.
\end{lemma}
\begin{proof}
The classes are flats since neither carrier contains a point of the
other classes. The three interior classes span $H$.
For the matching $12,34$ the plane through the corresponding pair
and the first carrier meets $H$ in that carrier and contains neither
of the two other exterior points, as their joining edges to an
endpoint have anchors off the carrier. The same argument applies
to $13,24$ and the second carrier. In $H$ the line through $q$
and $[u+v]$ meets the two carriers at $-c,c$, respectively, and
the line through $q$ and $[v-u]$ meets both at $h_0$. These
parameters are excluded. The four coordinates of $q$ exclude
additional exterior points from the two remaining planes.
This verifies all flats of the proposed quotient. The determinant
tests in Lemma~\ref{lem:rows} give the last assertion.

The labels in $H$ form one flat, and $\{p_1,p_2\}$ and
$\{p_3,p_4\}$ are two more flats, since the two edge anchors on the first
carrier are absent. They give the cycle matroid of a triangle with
parallel edges as a quotient. This graph is planar, so the quotient
is also cographic.

Deleting any point leaves a spanning set, so there are no coloops.
In a $2$-separation one side must have rank
two and the other at most three. The former must contain an exterior
point since the four exterior points are independent. A line with an
exterior point has at most one interior point and at most two
exterior points. Deleting at most one interior point leaves $H$
spanned, since one full carrier and a point off it remain. Thus the
other side spans the whole space. Simplicity also rules out a
$1$-separation with both sides of size at least two by the same
argument.
\end{proof}

\subsection{Simultaneous realization over a list of fields}
An incidence at a root of one irreducible factor may fail at
a root of another (Example~\ref{ex:union-quadratic}). The
construction below chooses the two cofactors so that all the
intermediate incidences agree at every root.

\begin{theorem}\label{thm:union}
Let $K_1,\ldots,K_m$ be a nonempty finite list of number fields.
There is a simple $3$-connected rank-four matroid $N$ with an elementary binary
quotient $Q$ such that $Q$ simplifies to $F_7$ and exactly two
parallel classes of $Q$ have rank two in $N$. For every field
$F$ of characteristic zero we have
\[
 N\text{ is representable over }F
 \quad\Longleftrightarrow\quad
 K_i\hookrightarrow F\text{ for some }1\le i\le m.
\]
Moreover, $N$ has a rank-two quotient that is both graphic and
cographic.
\end{theorem}

If some $K_i=\Q$, use Lemma~\ref{lem:template}
with $a=3$, $b=1$ and $X=Y=\{5,6,7,8\}$. The matrix is rational.
Henceforth all degrees are at least two. For each $i$ choose an
integral primitive element $\alpha_i$ of $K_i$ which is not a root
of unity. In degree two write $K_i=\Q(\sqrt{m_i})$ with $m_i$ a
squarefree integer different from $0,1$ and take
$\alpha_i=2\sqrt{m_i}$. This has trace zero and is not a root of
unity, even when $m_i=-1$. In higher degree one can multiply an
integral generator by a sufficiently large integer.
Let $g\in\Z[X]$ be the product of their distinct monic minimal
polynomials. Write $D=\deg g$ and $d=2D$, so $D\ge2$ and
$g(0)\ne0$. We regard the roots of $g$ as lying in
$\overline{\Q}$. Each root $a$ is irrational, is not a root of
unity, and satisfies
\begin{equation}\label{eq:union-trace}
  r a+s+t/a=0,\quad r,s,t\in\Q
  \quad\Longrightarrow\quad s=0 .
\end{equation}
Indeed, in degree two both $a$ and $1/a$ have trace zero. In
higher degree one can multiply by $a$ and use the minimal polynomial.

\subsection{Choice of two multiples}

For $p(X)=\sum_{j=0}^d c_jX^j$ put
\[
  D_k(p,a)=\sum_{j>k}c_j a^{j-k} \qquad (0\le k\le d).
\]
If $p(a)=0$, then $D_0=-c_0$, $D_d=0$, and
\begin{equation}\label{eq:union-rec}
  D_{k-1}=a(D_k+c_k)\qquad(1\le k\le d),
\end{equation}
where we suppress $p,a$ when they are fixed.

\begin{lemma}\label{lem:union-multiples}
There are polynomials $h_1,h_2\in\Z[X]$ of degree $D$, coprime in
$\Q[X]$, such that both $p=gh_1$ and $p=gh_2$ satisfy the following
conditions.
\begin{enumerate}
\item Every $c_k$ lies outside $\{0,-1\}$.
\item For every root $a$ of $g$ and $1\le k<d$,
\[
 D_k(p,a)+e\notin\Q
 \qquad\text{for } e\in\{0,a,-a,1/a,-1/a\}.
\]
\end{enumerate}
\end{lemma}

\begin{proof}
Let $h=\sum_{j=0}^D u_j X^j$ vary. Each coefficient of $gh$
is a nonzero linear form in the $u_j$, since the constant and
leading coefficients of $g$ are nonzero. For a root $a$ of $g$,
the coefficient of $u_j$ in $D_k(gh,a)$ is $D_{k-j}(g,a)$,
interpreted as zero for $k-j<0$ or $k-j\ge D$. For negative indices
this follows from $g(a)=0$. For $1\le k\le D$ take $j=k-1$.
The coefficient is $D_1(g,a)=-g(0)/a-g_1$, where $g_1$ is the
coefficient of $X$ in $g$. For $D<k<2D$ take $j=k-D+1$.
The coefficient is $D_{D-1}(g,a)=a$. In each case it is irrational.
Thus, after projection to the $\Q$-vector space $\Q(a)/\Q$,
each forbidden equality cuts out a proper affine subspace or the
empty set.

The integer lattice is Zariski dense in $\Q^{D+1}$, so an integral
choice of $h_1$ avoiding all these conditions exists. When choosing
$h_2$, also avoid the proper linear subspaces of polynomials divisible
by any one of the irreducible factors of $h_1$ over $\Q$.
\end{proof}

\subsection{Affine maps and their intermediate values}

Write $s(x)=-x$ and $f(x)=ax+b$ with $a\ne0$. Read composition from
right to left. The map $C=fsf^{-1}s$ sends $x$ to $x+2b$. Consequently
\begin{equation}\label{eq:union-word}
 W_p=C^{c_0} f C^{c_1} f\cdots f C^{c_d} f^{-d},
 \qquad W_p(x)=x+2b\,p(a).
\end{equation}
Indeed, the word is the product of the translations
$f^k C^{c_k} f^{-k}$ for $0\le k\le d$.

For each of the two polynomials in Lemma~\ref{lem:union-multiples},
expand $W_p$ into the letters $s,f,f^{-1}$, using $C^{-1}$ for
negative powers. Starting at an indeterminate $z$, record the initial
value and every successive value. In the next lemma $b=1$ and $a$
is a root of $g$, so each recorded value is an affine function of $z$
and the final value equals $z$.

\begin{lemma}\label{lem:union-incidence}
For any two positions in this list, with values $x,y$, the truth
of each identity
\[
             y=x,\qquad y=-x,\qquad y=ax+1
\]
in $\overline{\Q}[z]$ is independent of the root $a$ of $g$.
The proof only needs $p(a)=0$, conditions (i)--(ii) in
Lemma~\ref{lem:union-multiples}, and the stated properties of $a$.
In particular $p$ need not be squarefree.
\end{lemma}

\begin{proof}
Set $z_k=f^{-k}(z)$. Each recorded value has the form
$\sigma(z_k+2\delta)$, where $\sigma=\pm1$. The possibilities
for the level $k$ and the offset $\delta$ are
\[
\begin{array}{c|c|c}
 \text{position}&\text{index}&\delta\\ \hline
 E_k& k & 0\\
 U_k(j)& k & D_k+j\\
 V_k(j)& k+1 & (D_k+j)/a
\end{array}
\qquad (0\le k\le d,\ j\in\Z).
\]
The positions $E_k$ occur during the initial $f^{-d}$. On reaching
the factor $C^{c_k}$ the value is $z_k+2D_k$, by
\eqref{eq:union-rec}. Its successive translations change $j$ in
unit steps from $0$ to $c_k$. For an input $x$ the intermediate
values, including both endpoints, are
\[
\begin{array}{c|ccccc}
 C      &x&-x&-(x+1)/a&(x+1)/a&x+2\\
 C^{-1} &x&(x-1)/a&-(x-1)/a&-x+2&x-2 .
\end{array}
\]
Since $z_{k+1}=(z_k-1)/a$, these two rows give the indicated
forms with indices and signs determined by the position alone.

The slope of a value of index $k$ is $\sigma a^{-k}$. As $a$ is
not a root of unity, an identity $y=\pm x$ requires the same
level, the prescribed sign relation and equal offsets. Comparisons
with $E_k$ are settled by Lemma~\ref{lem:union-multiples} and the
fixed endpoint values $D_0,D_d$. Within either the $U$ row or the $V$ row, offsets at a fixed
level agree exactly when the integers $j$ agree. Comparing
$U_k(j)$ with $V_{k-1}(l)$ gives $j-c_k=l/a$, which holds exactly
when $j=c_k$ and $l=0$.

For $y=ax+1$, the slopes require $x$ to have index $k+1$ and $y$
index $k$ with the same sign $\sigma$. Put
$\epsilon=(\sigma-1)/2\in\{0,-1\}$. We must test
$\delta_y=a\delta_x+\epsilon$. If one position is in the first
row, the test either compares constants or asks whether some
$D_i$ is an integer plus one of $0,\pm a,\pm1/a$. At the internal
indices this is impossible by Lemma~\ref{lem:union-multiples}.
At the endpoints the offsets $D_0,D_d$ are fixed integers, so
irrationality of $a$ settles these tests independently of the root.
The remaining tests are
\[
\begin{array}{c|c|l}
 x&y&\text{equation}\\ \hline
 U_{k+1}(j)&U_k(l)&a(j-c_{k+1})+\epsilon-l=0\\
 V_k(j)&U_k(l)&j+\epsilon-l=0\\
 V_k(j)&V_{k-1}(l)&j+\epsilon-c_k-l/a=0\\
 U_{k+1}(j)&V_{k-1}(l)&a(j-c_{k+1})+\epsilon-c_k-l/a=0 .
\end{array}
\]
Here only rows with indices in the indicated ranges are used.
The first three tests are independent of the root by irrationality.
The last is impossible by \eqref{eq:union-trace}, since
$c_k\notin\{0,-1\}$.
\end{proof}

\begin{proof}[Proof of Theorem~\ref{thm:union}]
For $P_1=gh_1$ and $P_2=gh_2$, use independent indeterminates
$z,z'$ as starting values. Identify positions with identical
affine functions. This identification is independent of the root
by Lemma~\ref{lem:union-incidence}. No identity in that lemma can
involve both lists, since all slopes are nonzero.

Specialize $(z,z')$ to a pair of rational numbers. For every root
of $g$ require that none of the three relations in the lemma hold
unless it is an identity. Also require that no value equal any of
\[
      1,\quad -1,\quad -1/(a+1),\quad 1/(a+1),\quad 1/(1-a).
\]
In addition, exclude the four values
\[
                0,\quad -2/a,\quad 1+a,\quad 1-a.
\]
These exclude $f(t)=\pm1$ and $t=f(\pm1)$, which could produce
incidences with the unlabelled points at parameters $\pm1$.
Each forbidden equality cuts out a proper affine hyperplane or
the empty set. Since $\Q^2$ is Zariski dense in $\overline{\Q}^{\,2}$,
we can avoid all of them at once. For a root $a$, denote the
resulting labelled set by $T_a$.
It lies in $\Q(a)$. The first occurrence of $C$ or $C^{-1}$ in
$C^{c_d}$ gives five distinct values, by the two displayed
rows in the proof of Lemma~\ref{lem:union-incidence} and the fact
that $a\ne\pm1$.

Since $q=(2-a,a,-2-a,a)^t$ and $a$ is irrational, all its coordinates
are nonzero. Lemma~\ref{lem:template} now gives the same labelled matroid
$N=N(a,1;T_a,T_a)$ at every root, with both asserted quotients.
Every embedding of some $K_i$ into $F$ therefore yields an
$F$-representation.

Conversely, normalize an $F$-representation by Lemma~\ref{lem:normal}.
Each position $i$ gives two labels $A_i,B_i$. The first relation
in \eqref{eq:dictionary} forces their parameters to agree. For a
step from $i$ to $j$, the second relation recovers $s$ when the
letter is $s$. The collinearity of $A_i,B_j,q$ recovers
$f(x)=a'x+b'$ with $a'\ne0$, and that of $A_j,B_i,q$ recovers
$f^{-1}$. Thus the same two words close in the new representation.
The endpoints of the first $C$ or $C^{-1}$
have distinct labels on the first carrier. Their parameters differ
by $\pm2b'$, so $b'\ne0$.
By \eqref{eq:union-word}, $P_1(a')=P_2(a')=0$. Since $h_1,h_2$ are
coprime over $\Q$, we have $g(a')=0$. The irreducible factor
vanishing at $a'$ supplies the required embedding.
\end{proof}

\begin{example}\label{ex:union-quadratic}
For $\Q(\sqrt2)$ and $\Q(\sqrt3)$ the unscaled generators
already have trace zero and are not roots of unity. Take
$g=(X^2-2)(X^2-3)$. The word $W_g$ alone does not have
the same incidences at $\sqrt2$ and $\sqrt3$. Indeed, in the
notation of Lemma~\ref{lem:union-incidence}, the values at $E_2$
and $U_2(-2)$ are $z_2$ and $z_2+2(a^2-2)$, respectively. These
coincide at $\sqrt2$ only.

For the two auxiliary polynomials one can take
\[
 h_1=-1-2X-2X^2-2X^3-2X^4,\qquad h_2=h_1+X .
\]
They are coprime since $h_1(0)\ne0$. The coefficients of $gh_1,gh_2$
in ascending order are
\[
 (-6,-12,-7,-2,-3,8,8,-2,-2),\qquad
 (-6,-6,-7,-7,-3,9,8,-2,-2).
\]
For $1\le k\le7$ and $s=a^2\in\{2,3\}$, the coefficient of $a$
in $D_k$ is $\sum_{j\ge0}c_{k+1+2j}s^j$, taking $c_i=0$ for $i>8$.
For both lists its absolute value is at least two. Hence the
conditions of Lemma~\ref{lem:union-multiples} hold and the
construction gives one matroid representable in characteristic
zero precisely over fields containing $\sqrt2$ or $\sqrt3$.
\end{example}

\begin{proof}[Completion of the proof of Theorem~\ref{thm:main}]
A root of a nonzero polynomial in characteristic zero gives an embedding
of the field of one of its irreducible factors. Conversely take
the product of minimal polynomials of integral primitive elements.
The empty list corresponds to $1$. For nonempty lists apply
Theorem~\ref{thm:union} and Lemma~\ref{lem:template}. For the
empty list take the binary projective geometry $\mathrm{PG}(3,2)$.
It contains $F_7$ and projects onto a rank-three binary quotient.
It is $3$-connected since a proper flat has at most seven points,
so in every partition at least one side spans. By simplicity,
the other side has rank at least two if it contains two points.
\end{proof}

\section{Deciding rational representability}\label{sec:alg}
The field description gives an existence criterion. We now
check the computational cost over subfields of the reals and
explain why passing from a rank-three quotient to a rank-two
quotient changes the decision problem.

\subsection{Finding the quotient and testing real feasibility}

Put $n=|E(N)|$. Given the ground set and the basis list of $N$, we seek a
rank-three binary quotient $Q$. After simplification of $N$, the
loop flat of $Q$ is empty or a singleton, and every point flat of
$Q$ is a flat of $N$ of rank at most two. Enumerate the spanning
restrictions of $F_7$ and, for each, the possible loop flats and
at most seven closures of sets of size at most two. Remove the
loop flat from each proposed point flat, test the resulting
partition and check that the preimage of every binary flat is
a flat of $N$. These tests use polynomially many rank queries.
One quotient suffices. Ranks can be read from the basis list,
which in turn can be recovered with $\binom n4$ rank queries.

\begin{lemma}\label{lem:realtest}
Real representability on $\class_1$ is decidable in deterministic
polynomial time.
\end{lemma}
\begin{proof}
We test two possible forms of a realization. If there is a quotient
loop $e$ after simplification, $N/e=Q\setminus e$. Project from $e$ and group the remaining labels by their at most
seven projected directions. If the quotient is loopless and the
carriers are concurrent, project from their common point, which is
unlabelled. With one carrier choose an unlabelled point on it, and
with no carriers choose a point avoiding the labels. In each case
after scaling, the columns other than a possible labelled centre
can be written
\[
                          (v_{i(e)},z_e)^t
\]
with at most seven unknown three-vectors $v_i$, one per quotient
point, and the centre, if labelled, is the last coordinate vector.
The same form works for two carriers since they intersect.
It suffices to solve the determinant conditions for these columns.
No test that the projection itself represent $Q$ is imposed.

Fix the three-vectors temporarily. All maximal minors are affine
linear in the heights $z_e$. Homogenize and test the ranks of the
equation matrix and each one-row augmentation as in
Proposition~\ref{prop:eliminate}. For a real matrix $D$ write
$\det(I+tD^{\mathrm{t}}D)=\sum_j b_j(D)t^j$. Its degree is the
rank of $D$ by the spectral theorem. Thus adjoining a row to form
$D'$ increases the rank exactly when, for some $r$, we have
$b_r(D)\ne0$, $b_j(D)=0$ for $j>r$, and $b_{r+1}(D')\ne0$.
This criterion uses the real field and expresses all rank tests as
Boolean combinations of polynomial
conditions on at most $21$ variables. Each matrix has $O(n)$ columns
and $O(n^4)$ rows, with entries of bounded degree and coefficient
size. The polynomials in $t$ and the vector coordinates have degree
$O(n)$ and coefficients of polynomial bit length by determinant
expansion. They can be recovered in polynomial time by interpolation
on an integer grid in a fixed number of variables. Fixed-dimensional
real feasibility is polynomial in these bounds~\cite[Theorem~1.1]{Renegar}.

It remains to test a triangle of carriers. Their indices then form
a complete binary line and there are at most four exterior points.
Put the plane at infinity and take the three carriers as the coordinate
sides of the triangle of directions. For an exterior pair, the
direction of the joining line lies on the carrier indexed by the
binary difference of that pair and on neither of the other two.
Indeed, adjoining the pair to the assigned class gives rank three,
and adjoining it to another expanded class gives rank four.
Hence on each affine coordinate the two values agree precisely
when the binary difference has the corresponding type. Identifying
the exterior indices with a subset of the affine binary plane, each
coordinate has at most two values. Independent translations and
scalings therefore give the corresponding subset of
\[
               (0,0,0),\quad(0,1,1),\quad(1,0,1),\quad(1,1,0).
\]
This also works if a coordinate is constant. The interior columns
have projective directions $(1,x,0),(0,1,y),(z,0,1)$ with nonzero
parameters. For any subset of these exterior points the same
signed monomial tests as in Lemma~\ref{lem:many} apply. Each
exterior edge has a zero coordinate and two entries $\pm1$
in its direction, and the plane of an exterior triple has a
normal with entries $\pm1$. Use Lemma~\ref{lem:torus}. The
concurrent and triangular possibilities together are exhaustive.
\end{proof}

\begin{proof}[Polynomial-time part of Theorem~\ref{thm:decision}]
If the real test fails, return $1$ since every field under
consideration is a subfield of $\R$. If it succeeds and the quotient
is not a Fano quotient with exactly two expanded classes, rational
descent gives a representation over $\Q$, so return $T$.

In the remaining case apply Section~\ref{sec:two}. Test $a=1$ and
$a=-1$ separately. If either test or the generic test succeeds,
return $T$. Otherwise return the product of the factors retained
in the proof of Theorem~\ref{thm:upper}. A linear factor is
equivalent to rational representability. When a real representation
exists, $\delta(N)$ is the least degree of a factor with a real root.

Compute the generic ranks separately for the equation matrix and
each augmentation. Ranks over $\Q(T)$ can be obtained by taking
the maximum at $O(n)$ distinct integers, using more evaluations
than the degree of any minor. A specialization of maximum rank
selects the rows and columns of a nonzero minor of that order.
Integer interpolation of its determinant uses polynomially many
bits by the determinant bound. Factorization over $\Q$ takes
polynomial time~\cite[Theorem~3.6]{LLL}. To test a factor of degree $e$,
replace each matrix entry by its rational $e$-by-$e$ multiplication
matrix in the power basis of the residue field. The rational
rank is $e$ times the rank over that field. The bit sizes are
polynomial by the factor height bound~\cite{Mignotte} and
polynomial reduction modulo the factor. Standard real root
isolation~\cite[Theorem~2 of the preprint]{SM} suffices for the degree calculation.
The numbers of rows, tests and factors are all polynomial.
\end{proof}

\subsection{Four points outside a plane}

\begin{lemma}\label{lem:fourout}
From any rank-three matroid $P$ one can construct, in polynomial
time on complete basis lists, a simple $3$-connected rank-four
matroid $N\in\class_2\setminus\class_1$ such that, over every
infinite field $F$, $N$ is representable if and only if $P$ is.
A hyperplane contains all but four elements of $N$, and
$|E(N)|=\max\{|E(\si P)|,4\}+4$.
For every $j\ge1$, the characteristics admitting a $j$-folded
representation over a division ring are the same for $P$ and $N$.
\end{lemma}
\begin{proof}
Let $H$ be the simplification of $P$, adding one point freely
in rank three if only three points remain. Add a coloop, then
three free points in rank four. Write $O$ for these four exterior
points. A four-set is a basis precisely when it meets $O$ and
its intersection with $H$ is independent. This gives the basis
list in polynomial time. Over an infinite field a free extension
is obtained by avoiding finitely many proper subspaces. Conversely
one restricts to $\si P$ and restores parallel copies and loops.

The plane $H$ and any partition of $O$ into two pairs give three
flats, hence a binary rank-two quotient. Suppose a binary quotient
of rank three exists. For every basis $D$ of $H$, the restriction
to $D\cup O$ is $U_{4,7}$ before taking the quotient. Thus every
four of these seven labels span the binary plane in the quotient.
Each of the seven Fano lines contains at most three labels, counting
a zero vector on every line. The total capacity is $21$. A nonzero
vector contributes three incidences and a zero vector seven, so all
vectors are nonzero and each line has exactly three labels.
The three lines through a point of multiplicity $m$ count
$7+2m=9$ incidences. Hence the seven vectors are distinct.

Fix $x\in H\setminus D$. Its fundamental circuit in $D\cup\{x\}$
contains at least two elements of $D$ by simplicity. Replacing
either of them by $x$ gives another basis of $H$. In the quotient
$x$ would have to equal each of the two different vectors removed,
a contradiction.

Finally $O$ is a basis and every triple meeting $O$ is independent.
A rank-two side whose complement has rank at most three must meet
$O$ and so consists of two points. After deleting any two points
there remain two interior and two exterior points, which form a
basis. This also rules out coloops and proves $3$-connectivity.

For the last assertion, restriction gives one implication after restoring loops
and parallel copies. Conversely, pass if necessary to a central
Laurent series extension to obtain infinite center. Give the coloop
a new $j$-dimensional summand. In ambient rank $s$, choose the
vectors of each free $j$-space successively. After $i<j$ choices,
avoid the sum of their span with the span of each nonspanning
subset. These finitely many sums have dimension at most
$(s-1)j+i<sj$ and cannot cover the ambient space over the infinite
center. This applies also to the preliminary free point in rank three.
\end{proof}

Consequently any simultaneous prescription of the division-ring
characteristics at the different folds in rank three persists in
$\class_2\setminus\class_1$.

\begin{theorem}\label{thm:hard}
Fix any number field $K\ne\Q$. Rational representability for
the matroids in Lemma~\ref{lem:fourout}, even given a representing
matrix over $K$, is many-one equivalent to $\mathrm{H10}(\Q)$.
Real representability on $\class_2\setminus\class_1$ is
$\exists\R$-complete on complete basis lists.
\end{theorem}
\begin{proof}
Let $G\in\Z[T]$ be the minimal polynomial of an integral primitive
element of $K$. For an input polynomial $P$ in variables $X$ with
integer coefficients, use the affine scheme
\begin{equation}\label{eq:hard}
              \Spec\bigl(\Z[X,T]/(P(X)G(T))\bigr).
\end{equation}
It has a $K$-point regardless of $P$. It has a rational point
exactly when $P$ has a rational zero.

Cartwright's construction
\cite[Proposition~5.2 and Theorem~5.3]{Cartwright} gives a rank-three matroid whose
normalized realization space is an open subscheme of the product
of~\eqref{eq:hard} with affine space, mapping surjectively onto
\eqref{eq:hard}. The construction fixes projective coordinates.
Over an infinite field the two schemes have points simultaneously,
since the fibre over any point defined over that field is a
nonempty open subset of affine space and hence has a point over
the same field.

The construction is effective. Translate the defining equation
into an elementary monic representation by introducing variables for
intermediate operations, form the prescribed incidences and
apply Lemma~\ref{lem:fourout}. To obtain a representing matrix,
enumerate matrices over the fixed computable field $K$ and compare
their maximal minors with the basis list. The $K$-point above
guarantees termination for every input, independently of whether
$P$ has a rational zero.

Conversely recover the bases from the matrix and prescribe the
zero and nonzero maximal minors of a rational matrix. Invert the
product of the proposed nonzero minors with one new variable.
A sum of squares combines the resulting rational equations into
one integer polynomial equation. This proves the equivalence.

For the real lower bound start from the rank-three instances of
Kim, de Mesmay and Miltzow~\cite[Theorems~1 and~2]{KMM}.
The independent triples in their input list are precisely the
bases. Apply Lemma~\ref{lem:fourout} directly. The determinant conditions in rank
four have polynomial size, proving membership. If the input
class itself is to be tested, the quotient enumeration above also
works for rank two, with at most three point flats of rank at most
three and a loop flat of rank at most two.
\end{proof}

This proves the remaining part of Theorem~\ref{thm:decision}.
Taking \(K=\Q(\sqrt2)\), even distinguishing \(\delta(N)=1\)
from \(\delta(N)=2\) on these inputs would decide \(\mathrm{H10}(\Q)\).
There is also an obstruction to extending Theorem~\ref{thm:main}
to this class.

\begin{corollary}\label{cor:conic}
Even among $\Q(\sqrt2)$-representable examples in
$\class_2\setminus\class_1$, the class $\Sp(N)$ need not have
the form~\eqref{eq:union}.
\end{corollary}
\begin{proof}
Apply the same universality theorem and Lemma~\ref{lem:fourout}
to the affine conic $x^2+y^2=3$. It has the point $(1,\sqrt2)$.
It has no rational point. In a primitive integral solution of
$X^2+Y^2=3Z^2$, reduction modulo three gives $3\mid X,Y$
and substitution gives $3\mid Z$. The matroid is representable over
the function field of this conic. Since the conic is geometrically
integral, $\Q$ is algebraically closed in that function field.
Indeed, a nontrivial finite subextension would acquire zero
divisors on tensoring with $\overline{\Q}$, contradicting geometric
integrality. No list in~\eqref{eq:union} can give this behaviour.
\end{proof}

\section{Representations over division rings}\label{sec:binary}
Theorem~\ref{thm:upper} singles out two expanded classes as the
only case in which a real representation in \(\class_1\) need not
imply a rational one. We now ask whether passing to a division ring
can enlarge the characteristic set in this case. The slope of
Section~\ref{sec:two} becomes an operator \(T\). Although the other
blocks need not commute with \(T\), the coefficients in the rank
tests are polynomials in \(T\) acting on the same side. This will
allow us to recover a field representation in the same characteristic.

We first record the restrictions on characteristic sets that
we will need for comparison. For subspaces we use row vectors and
left scalars unless otherwise stated. In Sections~\ref{sec:filters}
and~\ref{sec:decisions} we also let matrices act by left
multiplication on columns in a right vector space.

\subsection{The binary case}
Recall that a matroid is regular if it is representable over
every field.

\begin{proposition}\label{prop:binary}
For a binary matroid \(N\) and every \(n\ge1\),
\[
 \FSC_n(N)=\begin{cases}
 \Ch &\text{if \(N\) is regular},\\
 \{2\} &\text{otherwise}.
 \end{cases}
\]
\end{proposition}
\begin{proof}
Direct sums of ordinary representations give the assertions for
regular matroids and in characteristic two. Folded representability
is inherited by deletion and by contraction, the latter by taking
the quotient by the space of the contracted element. It is also
preserved by duality after replacing \(D\) by its opposite ring.
Indeed, for a loopless input take the kernel \(K\) of the sum map
\(\bigoplus_e V_e\to\sum_e V_e\). Restrict the coordinate
functionals of each summand to \(K\). On \(A\) their span has
dimension
\[
 \dim K-\dim\bigl(K\cap\textstyle\bigoplus_{e\notin A}V_e\bigr)
       =n\bigl(|A|-r(N)+r_N(E(N)\setminus A)\bigr).
\]
This suffices for the two loopless minors below.

A nonregular binary matroid has an \(F_7\) or \(F_7^*\) minor
by Tutte's characterization \cite{Tutte,Oxley}. In a folded representation
of \(F_7\) normalize three of the four points of a cap to the
coordinate summands and the fourth to \((s,s,s)\), using its
three isomorphic projections. The other points, determined by
intersections of opposite pairs, have spaces
\((s,s,0),(s,0,s),(0,s,s)\). Their sum has dimension \(3n\)
when two is invertible, whereas the Fano line requires \(2n\).
This proves the assertion.
\end{proof}

\subsection{Necessary conditions at each fold}
The upper bounds on the complexity of the characteristic sets
have a common source. At a fixed fold, failure of a representation
in a specified characteristic can be certified by a finite proof.

For \(n=1\) finiteness of a skew characteristic set omitting
zero is due to V\'amos, as reported in \cite[\S3.4]{EH} and
\cite[Proposition~2.5]{BG}. For certificates at fold one see
\cite[Theorems~5.11 and~5.15]{BG}. We need a uniform argument for all folds.

\begin{lemma}\label{lem:tree}
For every finite matroid $M$ and $n\ge1$, the set $(\{0\}\cup\PP)\setminus\FSC_n(M)$ is c.e.\ uniformly in $M$ and $n$. If $\FSC_n(M)$ is infinite, then $0\in\FSC_n(M)$.
\end{lemma}
\begin{proof}
Restrict the ambient space to the span of the element spaces, of dimension $nr(M)$. Assign to each $e$ a block of $n$ unknown rows of length $nr(M)$, allowing a zero block for a loop. Stack the blocks for $X\subseteq E(M)$ into $A_X$. Elimination over a division ring gives
\[
 \rk A_X=n r_M(X)
 \quad\Longleftrightarrow\quad
 P_X A_X Q_X=\begin{pmatrix} I_{n r_M(X)}&0\\0&0\end{pmatrix}
 \quad\text{for some invertible }P_X,Q_X.
\]
The element blocks are shared by all subsets. Quantify over their entries and, separately for each $X$, over the entries of $P_X,Q_X$ and their inverses. This gives a finite existential sentence equivalent to the existence of the representation.

Adjoin this sentence to the division ring axioms. For characteristic $p\in\PP$ add $p\cdot1=0$, and for characteristic zero add $m\cdot1\ne0$ for all $m\ge1$. In either case the axioms are c.e. By first-order completeness \cite{Enderton}, the characteristic is excluded exactly when a proof of a contradiction exists. Searching in parallel enumerates the exclusions.

If infinitely many primes are permitted, any finite selection of the characteristic-zero axioms holds with the representation sentence in a sufficiently large permitted characteristic. Compactness gives a representation in characteristic zero.
\end{proof}

For any fixed \(n\) the set \(X=\FSC_n(N)\) therefore satisfies
the first line of \eqref{eq:conditions}. Writing
\(\mathcal R(N,n,q,s)\) for failure to find a contradiction in
the first \(s\) steps, we have
\begin{equation}\label{eq:proof-search}
 q\in\FSC_n(N)\iff\forall s\,\mathcal R(N,n,q,s),
 \qquad
 q\in\FSC(N)\iff\exists n\ge1\,\forall s\,\mathcal R(N,n,q,s).
\end{equation}
This proves necessity in both assertions of Theorem~\ref{thm:skew}.

\subsection{Descent for two expanded classes}
The next theorem gives the two-line case of the comparison
in Section~\ref{sec:geometry}. It applies even when the division
ring has infinite dimension over its center.

\begin{theorem}\label{thm:twoskew}
Let \(N\) be simple of rank four with a loopless quotient simplifying
to \(F_7\) and exactly two expanded classes. For each \(n\ge1\),
\(\FSC_n(N)\) equals the set of characteristics in which \(N\) is
representable over a field.
\end{theorem}
\begin{proof}
One direction follows by direct sums. Take a folded representation
over \(D\), let \(V=D^n\) and use the endomorphism ring
\(R=\operatorname{End}_D(V)\), with \(AB=A\circ B\) even when
vectors of \(V\) are written as rows.
Let \(k\) be the prime field of \(D\) and use the labels of
Section~\ref{sec:two}.
For independent exterior points replace the coordinates there by
\[
 u=e_1-e_2,\qquad v=e_1-e_3,\qquad w=e_1-e_2-e_3+e_4 ,
\]
which form a basis of the kernel of summation over every prime field.
In a coordinate expression \(uX\) the map \(X\in R\) is followed
by inclusion with coordinate coefficients \(u\).
Denote the spaces of the two carriers by $L_A,L_B$,
their common $n$-space by $W$, and their sum by $H$. The exterior
spaces $P_i$ are complementary to $H$, so we can use their
projections onto the common quotient to identify each with $V$.

If the exterior labels are independent, the ambient space is
$V^4$ and $H$ is the kernel of addition. Write $uV$ for
the image of the coordinate inclusion with coefficients $u$.
The intersection $(P_1+P_2)\cap H$ is $uV$. It lies in $L_A$
because $L_A+P_1+P_2=L_A+P_1$ by the matching flat. The other
edge gives $(u-w)V$, so $L_A=uV+wV$. Likewise $L_B=vV+wV$.

In the coplanar case the exterior span $K$ has dimension $3n$. Let
$p_i:V\to P_i$ be the sections of the projection along $H$.
The space $L_A\cap K$ has dimension $n$ because a matching edge
together with $L_A$ excludes the other exterior labels. Both
$p_2-p_1$ and $p_4-p_3$ map onto it. Similarly $p_3-p_1$ and
$p_4-p_2$ map onto $L_B\cap K$. The two images are complementary
in $H\cap K$ by independence of the first three exterior labels.
Consequently $p_4=p_2+p_3-p_1$ and $W$ is complementary to $K$.
Use $p_1,p_2-p_1,p_3-p_1$ for the first three coordinate maps
$r,u,v$ and choose an isomorphism $w:V\to W$.

In either case the interior subspaces are the images of
\begin{equation}\label{eq:operators}
                 uI+wX_i,\qquad vI+wY_j,\qquad -uT+vI+wB_0 .
\end{equation}
Here $i$ ranges over $A$, $j$ over $B$, and the last block
represents the singleton $q$, with $B_0\in R$. Indeed each $A$-label is complementary to $L_B$ in $H$, each
$B$-label to $L_A$, and $q$ to both. In particular $T$ is
invertible.

\emph{Recovering a scalar representation.}
For any ordered four labels, project away $W$. The three remaining
block rows are obtained by evaluating a $3$-by-$4$ matrix $P(t)$
at $T$. We claim that either the projected rank is at most $2n$
for every invertible $T$, or $P(t)$ has a maximal minor of the form
$c$ or $ct$ with $c\in k^\times$.

If $q$ is absent, $P(t)$ is constant. If there are no exterior
columns, the projection lies in $uV+vV$. Three exterior columns
remain independent after projection. Indeed every coordinate of
$w$ is nonzero in the independent case, and $W\cap K=0$ in the
coplanar case. Finally, if $q$ occurs with one or two exterior
columns, another interior column has direction $u$ or $v$.
Together with $v-tu$ and any exterior column, it gives a minor
of the required form.

In the low-rank cases all maximal minors of $P(t)$ vanish identically,
so the four-set stays dependent under specialization. Otherwise let $c(t)$
be the signed column of maximal minors of $P(t)$, with signs for
expansion along the last row. The entries of $P(T)$ belong to the commutative subring $k[T]$,
so the cofactor relation gives $P(T)c(T)=0$. One entry of
$c(T)$ is invertible. The map $c(T):V\to V^4$ is therefore
injective, and its image is the full kernel, which has dimension
$n$ by the invertible minor. Thus if $Z$ is the row of $w$-coordinates, the full rank is
\[
                            3n+\rk\bigl(Zc(T)\bigr).
\]
In particular $Zc(T)$ is zero for a nonbasis and invertible for
a basis. The coefficient matrices multiply the unknown blocks
on the \emph{right}. Only the coefficients need commute with each other.

Make $R$ a right $k[t]$-module by $U\cdot f=Uf(T)$.
Each test $Zc(T)$ is a sum of terms $U_i c_i(T)$, where
$c_i\in k[t]$ and $U_i$ is an unknown block or $I$.

We construct a field $K_0$ and a $k[t]$-linear map $\pi$ from $R$
to a $K_0$-vector space that sends every unit to a nonzero vector.
If $f_0(T)$ is singular for some nonzero $f_0\in k[t]$, choose an irreducible
factor $f$ with $f(T)$ singular. Take $K_0=k[t]/(f)$ and let $\pi$
be the quotient map to $R/Rf(T)$. Right multiplication by $k[T]$
preserves $Rf(T)$ and $f$ acts by zero on the quotient, so this
quotient is a $K_0$-vector space. No element of $Rf(T)$ is a unit,
since it vanishes on the nonzero kernel of $f(T)$. Otherwise take
$K_0=k(t)$ and the natural map to $R\otimes_{k[t]}K_0$. This map is
injective because every nonzero polynomial acts invertibly.
In both cases the image $\tau$ of $t$ in $K_0$ is nonzero since $T$
is invertible.

Extend scalars to an algebraic closure of $K_0$. On the span of the
$\pi(U_i)$ choose a linear functional $\lambda$ with
$\lambda(\pi(I))=1$ that is nonzero on all the images of the basis
tests. Each forbidden vanishing cuts out a proper affine subspace
or the empty set, and the field is infinite. Substituting $\tau$
for $T$ and $\lambda(\pi(U_i))$ for the remaining blocks preserves
the normalization and the vanishing pattern of the determinants,
since $\pi(U_i c_i(T))=\pi(U_i)c_i(\tau)$.
This produces a scalar representation over a field of the
same characteristic, possibly outside the given division ring.
\end{proof}

\section{Group equations and matroid representations}\label{sec:compression}
On the three sides of a triangle, a line meeting each side in a
prescribed point can express a product \(AB=C\). Over a field these
relations led to the monomial conditions of Lemma~\ref{lem:many}.
For matrix labels the order of the factors matters. By joining
such triples we can impose equations in a group of matrices.

To realize the pairs in Theorem~\ref{thm:skew}(i) we need equations
indexed by primes and positive integers, but only finitely many
points. Following Macintyre's approach to the word problem for
division rings \cite{Mac}, we first replace the countable system
by a finite one. Preserving the matrix size in this step is essential
because it determines the fold.

A group equation sets a word in unit variables and their inverses
equal to one. We may also mark finitely many variables \(x\) by
the condition \(x\ne1\). Call a matrix solution \emph{nondegenerate}
at a marked variable if \(x-I\) is invertible. For scalars over
a division ring this is equivalent to \(x\ne1\). In larger
dimensions we need to distinguish the two conditions.

\begin{theorem}\label{thm:transfer}
From a computably enumerable list of group equations with finitely
many marked variables one can effectively construct a simple
\(3\)-connected rank-four matroid \(N\) with a rank-three graphic
quotient simplifying to \(M(K_4)\). All but three elements are in
one plane. For each \(n\ge1\) and characteristic \(q\) we have
\[
 \begin{aligned}
 &\text{a solution nondegenerate at the marked variables}\\
 &\hspace{15mm}\Longrightarrow q\in\FSC_n(N)\\
 &\hspace{15mm}\Longrightarrow\text{a solution with the marked inequalities}.
 \end{aligned}
\]
The solutions here are in \(\GL_n(D)\) for some division ring \(D\)
of characteristic \(q\). The matroid has no multilinear representation
over any field.
\end{theorem}

The proof has two steps. Proposition~\ref{prop:compress} replaces
the list by finitely many equations and preserves the marked
values. Proposition~\ref{prop:triangle} realizes the finite system
on three lines and supplies the graphic quotient. In the reverse
direction the geometry recovers \(x\ne I\), which suffices for
the exclusions in the next sections. We prove
Theorem~\ref{thm:transfer} at the end of this section.

\subsection{Relations on an orbit}
A presentation will impose relations on the orbit of one matrix. For units write \(a\cdot z=aza^{-1}\) and
\([a,b]=aba^{-1}b^{-1}\). Given
\(H=\langle h_1,\ldots,h_m\mid R_1,\ldots,R_f\rangle\),
introduce units \(A_i,B_i,d,e\), write \(A=(A_i)_i\), and impose
for all applicable indices
\begin{equation}\label{eq:orbit-relations}
 [A_i,B_j]=1,\quad [A_i,d]=1,\qquad
 B_i\cdot e=A_i^{-1}\cdot e,\quad R_\ell(A)\cdot e=e.
\end{equation}
\begin{lemma}\label{lem:orbit}
Assume \eqref{eq:orbit-relations} and put $z=[d,e]$ and $h=(h_1,\ldots,h_m)$. For words $U,W$ in these generators,
\[
 U(h)=W(h)\quad\Longrightarrow\quad U(A)\cdot z=W(A)\cdot z .
\]
Equivalently, the conjugation action on the orbit of $z$ factors through $H$.
\end{lemma}
\begin{proof}
The relations in \eqref{eq:orbit-relations} give $A_i^\varepsilon\cdot e=B_i^{-\varepsilon}\cdot e$ for $\varepsilon=\pm1$. For $W=A_{i_1}^{\varepsilon_1}\cdots A_{i_l}^{\varepsilon_l}$ put
\[
 \overline W=B_{i_l}^{-\varepsilon_l}\cdots B_{i_1}^{-\varepsilon_1}.
\]
Replacing the rightmost letter acting on $e$ and commuting its replacement to the left gives $W\cdot e=\overline W\cdot e$ by induction. Thus for each relator $R=R_j(A)$,
\[
 R\cdot(W\cdot e)=R\cdot(\overline W\cdot e)
 =\overline W\cdot(R\cdot e)=W\cdot e.
\]
Both $W$ and $R$ fix $d$ under conjugation. Hence $R$ fixes $W\cdot z=[d,W\cdot e]$. The kernel of the permutation action on the orbit of $z$ contains the normal closure of the relators.
\end{proof}

\subsection{Extending division rings}\label{subsec:extensions}

We use ring coproducts of division rings over a common division
subring, which need not be central. We also use coproducts
\[
                        D *_k k\langle Y\rangle ,
\]
where \(k\) is the prime field of \(D\) and \(Y\) is a set of
noncommuting indeterminates. The free algebra is a coproduct of
one-variable polynomial rings over \(k\). The factors embed by
the normal form for coproducts \cite[Proposition~4.1]{Bergman}.
Both coproducts are free ideal rings by
\cite[Corollary~2.12]{Bergman}, applied on both sides.

An \(n\times n\) matrix is \emph{full} if it has no factorization
as an \(n\times r\) matrix times an \(r\times n\) matrix with \(r<n\).
Each coproduct embeds in its universal division ring of fractions,
where every full square matrix becomes invertible. A ring
automorphism preserves full matrices and extends uniquely to this
division ring \cite[Corollary~4.5.9 and Theorem~4.5.10]{Cohn}.

To adjoin a free \(n\times n\) matrix to \(D\), take \(n^2\)
distinct indeterminates in \(Y\) as its entries and pass to this
division ring of fractions. The matrix is full, since specializing
it to \(I_n\) over \(D\) rules out a factorization through a smaller
size. It is therefore invertible. We may adjoin a family of such
matrices with disjoint entries. Permuting them or multiplying each
on the left or right by a prescribed member of \(\GL_n(D)\) defines
an automorphism fixing \(D\). Indeed these substitutions on the
free entries have inverse substitutions over \(D\).

A group is bi-orderable if it has a total order invariant under
both left and right translation. For an action of such a group on
a division ring \(K\) by automorphisms, we use the convention
\(\bar g a=g(a)\bar g\) for \(a\in K\). For this crossed product the Mal'cev--Neumann
series ring is a division ring \cite[\S3]{FFS}. Consequently the
action is realized by conjugation, entrywise on matrices, using
the group symbol times \(I_n\). The prime field is unchanged.

\subsection{Preserving the matrix size}

\begin{proposition}\label{prop:compress}
Let \(\Sigma\) consist of a computably enumerable list of group
equations on countably many variables and the inequalities
\(x\ne1\) on finitely many specified variables. One can effectively
construct a finite system of group equations with the same
inequalities, with the following properties.
\begin{enumerate}
\item In any group, a solution of the finite system gives a solution
of \(\Sigma\) in the same group.
\item For every division ring \(D\) and \(n\ge1\), a solution of
\(\Sigma\) in \(\GL_n(D)\) gives a solution of the finite system in
\(\GL_n(D')\) for some division ring extension \(D'\) of \(D\).
\end{enumerate}
Both constructions preserve the values of the specified variables.
\end{proposition}

\begin{proof}
\emph{Finitely many variables.}
Use a computable indexing \(x_i\), \(i\in\Z\), allowing unused
indices. Replace each \(x_i\) by the word
\[
       w_i=(S^{-i}TS^i)E(S^{-i}TS^i)^{-1}E^{-1}.
\]
For each marked \(x_i\) keep its name and add \(x_i=w_i\).
We may keep any additional finite list of variables in the
same way, without imposing inequalities on them.
Reading the words recovers a solution of the original equations
in any group.

Conversely, given values \(M_i\in\GL_n(D)\) solving \(\Sigma\),
adjoin free matrices \(E_i\) for \(i\in\Z\). Let a free group on
\(S,T\) act by fixing \(D\) and sending
\[
                  S(E_i)=E_{i+1},\qquad T(E_i)=M_i E_i .
\]
Free groups are bi-orderable \cite[\S3.2]{CR}. Realize the action by
conjugation as above and set \(E=E_0\). Then
\((S^{-i}TS^i)\cdot E_0=M_i E_0\), so \(w_i=M_i\) for every \(i\).

\emph{Finitely many equations.}
Let \(G\) be the group on the remaining finite list of generators
\(g_1,\ldots,g_b\) with the resulting equations as defining
relations, omitting the inequalities. By Higman's embedding
theorem \cite{Hig}, in the effective form of
\cite[Theorem~2.2]{Ch}, embed \(G\) in a finitely presented group
\[
 H=\langle h_1,\ldots,h_m\mid R_1,\ldots,R_f\rangle ,
 \qquad g_j=P_j(h_1,\ldots,h_m)
\]
with explicit words \(P_j\). Write \(X_j\) for the variable
corresponding to \(g_j\), retaining the specified inequalities on
these variables. Impose \eqref{eq:orbit-relations} for this
presentation, put \(z=[d,e]\), and add
\[
       P_j(A)\cdot z=zX_j,\qquad [P_j(A),X_i]=1
                     \qquad(1\le i,j\le b).
\]
For every word \(W\) in the generators of \(G\), this gives
\[
       W(P_1(A),\ldots,P_b(A))\cdot z=zW(X_1,\ldots,X_b).
\]
Indeed each conjugation fixes the right factors, so their order
agrees with the order of the letters in \(W\). If \(W=1\) in
\(G\), the substituted word is trivial in \(H\), so
Lemma~\ref{lem:orbit} makes the left side equal to \(z\).
Cancellation proves the first assertion.

\emph{Extending a matrix solution.}
After the first step we have a homomorphism
\(\rho:G\to\GL_n(D_1)\) over a division ring extension \(D_1\) of
\(D\). Adjoin a free matrix \(Z\) to \(D_1\), obtaining \(L\).
Let \(G\) act on \(L\) by fixing \(D_1\) and taking
\(g(Z)=Z\rho(g)\). This is a left action, since
\(g(g'(Z))=Z\rho(g)\rho(g')\).

Choose representatives \(r\) of the left cosets \(H/G\), including
\(1\). Take one copy \(L_r\) of \(L\) for each representative and
form their ring coproduct over the prime field. If \(hr=r'g\)
with \(g\in G\), let \(h\) carry the copy of \(a\in L\) in
\(L_r\) to the copy of \(g(a)\) in \(L_{r'}\).
Uniqueness of the coset decomposition gives an action of \(H\)
on the coproduct, hence on its universal division ring of fractions
\(K\). On \(L_1\) the subgroup \(G\) acts as prescribed. We identify
\(D_1\) and the entries of \(Z\) with their images in this copy.

Adjoin a new family of free matrices \(E_h\) to \(K\), one for each
\(h\in H\).
On \(K\) let \(A_i\) act as \(h_i\), and let \(B_i,d\) act
trivially. Extend these automorphisms by
\[
 A_i(E_h)=E_{h_i h},\qquad B_i(E_h)=E_{h h_i^{-1}},\qquad
 d(E_h)=h(Z)E_h .
\]
Left and right translations commute, and
\(A_i d(E_h)=(h_i h)(Z)E_{h_i h}=d A_i(E_h)\). Thus the direct
product of the free group on the \(A_i\) and the free group on
the \(B_i,d\) acts. This group is bi-orderable, so realize its
action by conjugation in a division ring \(D'\).

Set \(e=E_{1_H}\) and \(X_j=\rho(g_j)\). The two translations give
\(B_i\cdot e=A_i^{-1}\cdot e\), and \(R_\ell(A)\cdot e=e\)
for each relator. Moreover \(z=[d,e]=Z\), so \(P_j(A)\) conjugates
\(z\) to \(zX_j\) and fixes every \(X_i\). This verifies the finite
system without changing the specified matrices. The choice of coset
representatives was used only to extend solutions and is unnecessary
for writing the finite system.
\end{proof}

\subsection{Three lines and a graphic quotient}\label{sec:triangle}
We now pass from a finite system to incidences. In the spirit of
Dowling geometries \cite{Dowling} and their use for encoding
presentations \cite{KY,KYa}, we put the variables on three lines
in a plane. The construction must keep the same labelled matroid
for every permitted solution. In particular, coincident partial
products of a word must not identify any of our points.

In a folded representation the three line spans may have a
common intersection. A commutator relation will exclude the case
of maximum intersection dimension. This is where the distinction
between a nonzero and an invertible difference becomes essential.

\begin{proposition}\label{prop:triangle}
Let \(\Sigma\) be a finite system of group equations and inequalities
\(x\ne1\) on specified variables. Suppose that \(\Sigma\) includes
\(h= g k g^{-1} k^{-1}\) and \(h\ne1\).
One can effectively construct a simple \(3\)-connected rank-four
matroid \(N\in\mathcal C_1\) with a graphic quotient simplifying to
the cycle matroid of \(K_4\), and with all but three points in a
plane. For every division ring \(D\) and \(n\ge1\) the following hold.
\begin{enumerate}
\item An \(n\)-folded skew representation of \(N\) over \(D\)
gives a solution of \(\Sigma\) in \(\GL_n(D)\).
\item A solution in \(\GL_n(D)\) for which \(x-I_n\) is invertible
at every specified inequality gives an \(n\)-folded skew representation
of \(N\) over an iterated Laurent series extension of \(D\) in central
indeterminates.
\end{enumerate}
\end{proposition}

\begin{proof}
Replace each variable without an inequality by a product of two
fresh variables, each required to differ from \(1\). A solution
of the new system gives one of the original system by substitution.
In the converse direction write any unit \(X\) as
\((X t^{-1})(t I_n)\) with \(t\) a fresh central indeterminate.
Both factors differ from \(I_n\) by units in the matrix ring over
\(D((t))\). Write the resulting equations as words equal to \(1\).
Delete empty words and pad the others with cancelling pairs so that
each has length at least two.

\smallskip
\noindent\emph{The plane.}
Take three disjoint sets \(S_{01},S_{12},S_{02}\) of points,
viewed as the sides of a triangle with its vertices omitted.
A transversal contains one point on each side. A word will be
encoded by a cycle of transversal lines.
For each letter \(x\) take distinct input points \(x^+,x^-\) on
\(S_{01}\). Its value will be \(x^+(x^-)^{-1}\) in terms of their
labels. Write each factor of a word as \(L_i R_i^{-1}\), reversing
the input pair for an inverse. Indices are cyclic within each word.

For each word use the following fresh points, with \(j\) ranging
over the same positions as \(i\).
\[
\begin{array}{c|c|c}
 S_{01} & S_{12} & S_{02}\\ \hline
 B_i,C_i & H_j,\ D_{j,e}\quad(e\in\{R_{j-1},L_j\})
         & A_j,\ E_{i,i},E_{i,i+1}
\end{array}
\]
At each of the two endpoints \((j,e)=(i,L_i),(i+1,R_i)\)
prescribe three transversal lines, writing \(ab=c\) for the triple
with points \(a,b,c\) in the indicated side order.
\begin{equation}\label{eq:triangle-cells}
 eD_{j,e}=A_j,\qquad B_iD_{j,e}=E_{i,j},\qquad C_i H_j=E_{i,j}.
\end{equation}
If \(R_{j-1}=L_j\), use just one \(D_{j,e}\) and one copy of
the first triple. The two endpoints have different indices, and
the two triples with result \(E_{i,j}\) share only their result.
Thus no pair is repeated in distinct triples, also across words
since only inputs are shared. These triples and the three sides
are the lines of size at least three of a simple rank-three
matroid on \(H\). All other pairs are two-point lines. Each side
has at least three points, by the commutator word.

In any group, the equations \eqref{eq:triangle-cells} imply, with
\(T_j=A_jH_j^{-1}\),
\[
 B_i^{-1}C_i=e^{-1}T_j,\qquad
 T_i=L_i R_i^{-1}T_{i+1}.
\]
Going once round the cycle enforces the word equation. In an
additive group the same argument uses differences in place of
quotients.

\smallskip
\noindent\emph{Three exterior points.}
Adjoin \(O=\{p_0,p_1,p_2\}\). Keep just the collinear triples
of \(H\). For distinct \(i,j,k\) and lines \(L\) of \(H\) other
than the three sides, take as planes \(H\), \(O\) and the sets
\[
 \begin{gathered}
 S_{ij}\cup\{p_i,p_j\},\qquad S_{ij}\cup\{p_k\},\\
 \{p_i,p_j,x\}\quad(x\in H\setminus S_{ij}),\qquad
 \{p_i\}\cup L .
 \end{gathered}
\]
We use \(S_{ji}=S_{ij}\). Every noncollinear triple belongs to a
unique listed plane, as one sees by counting its exterior points.
Each plane contains the line through any two of its points.

Take as bases the four-sets with no collinear triple that are
contained in no listed plane. For a noncollinear triple the points
that fail to extend it to a basis form precisely its listed plane.
This proves basis exchange, since any other basis has a point
outside that plane. Every pair lies in a noncollinear triple and
every such triple extends to a basis. Thus the indicated lines and
planes are exactly the rank-two and rank-three flats of \(N\).

In \(K_4\) take a triangle with vertices \(0,1,2\). Replace each
edge \(ij\) by the parallel class \(S_{ij}\) and label the three
edges to the fourth vertex by \(p_i\). The rank-one flats of
the cycle matroid are the sides and the exterior singletons.
Its rank-two flats are \(H\), the sets \(S_{ij}\cup\{p_i,p_j\}\)
and the sets \(S_{ij}\cup\{p_k\}\). All are flats of \(N\), giving
the desired quotient.

After deletion of any two points, two points of one side and
one of another still span \(H\), and an exterior point remains.
Thus there are no coloops. In a \(2\)-separation one side would
have rank two and its complement rank at most three. A rank-two
set meeting \(O\) has at most two points. A rank-two set in \(H\)
leaves all of \(O\) and at least one point of \(H\) in its
complement, which therefore spans \(N\). This proves
\(3\)-connectivity.

\smallskip
\noindent\emph{Recovering the equations.}
Restrict an \(n\)-folded skew representation to \(H\), using
left vector spaces and row vectors. The spans of \(S_{01}\)
and \(S_{12}\) have dimension \(2n\) and intersect in an
\(n\)-space \(V\). Choose one element space \(U\) on \(S_{01}\)
and one \(W\) on \(S_{12}\). A point off a side is complementary
to its span in the span of \(H\). Thus the latter space is
\(U\oplus V\oplus W\). In coordinates on these summands, the
span of \(S_{02}\) can be written
\[
                \{(x,y,z):x+yQ+z=0\}
\]
for some \(Q\in\Mat_n(D)\), since both \(U\) and \(W\) map
isomorphically onto the quotient by this span.

The point spaces on the three sides, respectively, now have the
forms
\[
 (s,sa,0),\qquad (0,tb,t),\qquad (s,sd,sc)
       \quad (s,t\in D^n),\qquad I_n+dQ+c=0 .
\]
Here \(c\) is invertible, as the third space is complementary to
the first side. Complementarity to the third side gives invertibility
of \(I_n+aQ\) and \(I_n+bQ\). Distinct inputs give invertible
differences \(a-a'\). A prescribed transversal line requires
\(d=a+cb\) by projection to the first and last summands. Hence
\[
                 (I_n+aQ)(I_n+bQ)^{-1}=-c .
\]
If \(Q\ne0\), the three labels \(I_n+aQ,(I_n+bQ)^{-1},-c\)
satisfy every product in \eqref{eq:triangle-cells}. Distinct
inputs give distinct labels since \((a-a')Q\ne0\). Reading the
cycles recovers the required solution over \(D\) itself.

If \(Q=0\), then \(c=-I_n\) and \(d=a-b\). The three labels
\(a,-b,d\) satisfy the same relations in the additive group of
\(\Mat_n(D)\). The commutator word forces the difference of the
two inputs for \(h\) to be zero, contrary to their distinctness.
This proves the first assertion in every characteristic.

\smallskip
\noindent\emph{Constructing the representation.}
Start with the solution in the second assertion, after the
substitution above. Identify central scalars with scalar matrices.
For each letter \(x\) with value \(X\) set
\(x^-=s_x I_n,\ x^+=X s_x\), using independent central
indeterminates. Input differences are invertible. For each word
solve \(T_i=L_iR_i^{-1}T_{i+1}\) backwards with \(T_1=I_n\),
which is consistent by the word equation. Multiply its \(T_i\)
by a common fresh central indeterminate \(\gamma\). With further
independent central indeterminates \(\alpha_j,\beta_i\) set
\[
 \begin{aligned}
 A_j&=\alpha_j,& H_j&=T_j^{-1}A_j,& D_{j,e}&=e^{-1}A_j,\\
 B_i&=\beta_i,& C_i&=B_iR_i^{-1}T_{i+1},& E_{i,j}&=B_i D_{j,e}.
 \end{aligned}
\]
These satisfy \eqref{eq:triangle-cells} at both endpoints.

For clarity, the monomials in \(\gamma,\alpha_j,\beta_i\) on
the three sides are, in order,
\[
 \{1,\beta_i,\beta_i\gamma\},\qquad
 \{\alpha_j/\gamma,\alpha_j\},\qquad
 \{\alpha_j,\beta_i\alpha_j\}.
\]
Different words use disjoint indeterminates. Unequal monomials
with unit coefficients have invertible difference over successive
central Laurent series extensions, by factoring the lowest term.
The only equal monomials on one side occur among inputs or among
\(D_{j,e}\) with the same \(j\), where input differences suffice.
In a transversal product the only matches with a third-side
monomial are an input times \(D_{j,e}\) against \(A_j\), or
\(B_iD_{j,e'}\) and \(C_iH_j\) against \(E_{i,j}\). In the first
case a wrong input \(a\) gives difference \((a-e)e^{-1}A_j\).
In the second a wrong \(e'\) gives \(B_i(D_{j,e'}-D_{j,e})\).
Thus every unprescribed product differs from its proposed result
by a unit.

Use a further two independent central indeterminates \(\sigma,\tau\)
to multiply all labels on the sides by \(\sigma,\tau,\sigma\tau\),
respectively. All previous tests are preserved. In the first
three summands of a direct sum of four copies of the resulting
row space, assign to the rescaled labels \(a,b,c\) the spaces
\[
 L_{01}(a)=(s,-sa,0),\qquad L_{12}(b)=(0,s,-sb),\qquad
 L_{02}(c)=(s,0,-sc),\qquad s\in D'{}^n ,
\]
where \(D'\) denotes the extended division ring and each expression
denotes the space traced out by \(s\). Two points of the same
side span its coordinate plane. A transversal spans dimension
\(2n+\rk(ab-c)\), by eliminating the first two coordinates.
This realizes \(H\).

Write \(r(s)\) for the fourth coordinate inclusion, and put
\(u(s)=(s,-s,0)\), \(v(s)=(0,s,-s)\). Give \(p_0,p_1,p_2\)
the images of \(r,r+u,r+u+v\), respectively. The span of each
pair \(p_i,p_j\) meets the span of \(H\) in \(L_{ij}(I_n)\).
These three spaces lie in the kernel of coordinate summation
on \(H\). Every interior point is complementary to that kernel,
since each rescaled label differs from \(I_n\) by a unit.
In particular, the exterior triple spans dimension \(3n\)
and adjoining any interior point gives dimension \(4n\).

For two exterior points and two interior points the test in \(H\)
is the triple formed by the interior points and \(L_{ij}(I_n)\).
It is dependent precisely when both points lie on \(S_{ij}\).
Indeed the side tests follow from invertibility of the label
differences, including differences from \(I_n\). In a transversal
with one identity label the two monomials in \(\sigma,\tau\)
are different, so the product test is invertible. A single
exterior point adds \(n\) to the dimension of every interior
span. This verifies all bases. Every independent set extends to
a basis, so its element spaces form a direct sum. For an arbitrary
set, a basis of the set gives the required lower bound on dimension.
Its closure gives the matching upper bound, since each listed
line spans dimension \(2n\) and each listed plane dimension \(3n\).
\end{proof}

\subsection{From a countable list to one matroid}
It remains to enforce a nontrivial commutator and exclude
multilinear representations. We use the obstruction from finite
quotients as in \cite[Theorem~6.5]{KPY}. Here a shift gives the obstruction
directly.
\begin{proof}[Proof of Theorem~\ref{thm:transfer}]
Add independent variables \(g,k,y,h\), impose \(h=[g,k]\ne1\), and
adjoin the relations
\begin{equation}\label{eq:infinite-shift}
                   [g,y^i k y^{-i}]=1\qquad(i\ge1).
\end{equation}
No finite group has such a solution, since some positive power of
\(y\) is the identity. These new conditions place no restriction
on the existence of solutions over division rings of a given
characteristic. Over the prime field adjoin commuting indeterminates
\(t_i\) for \(i\in\Z\). Let a free group on \(g,y\) act on their
rational function field by translation of \(t_0\) by one and by
the shift \(t_i\mapsto t_{i+1}\), respectively. Realize the action
by conjugation. Take \(k=t_0\), so \(h=(t_0+1)t_0^{-1}\).
Amalgamate with the given division ring over the prime field
and take scalar matrices for these four variables. The difference
\(h-I\) is invertible.

Apply Proposition~\ref{prop:compress}, retaining the names of
\(g,k,h\) at the first step and the inequality on \(h\). We may retain the relation
\(h=[g,k]\) explicitly, since the finite system recovers these
three values and forces that relation. Now apply Proposition~\ref{prop:triangle}.
This proves both implications, including the specified matrix size.

If a multilinear representation over a field existed, the finite
system would have a solution in a matrix group over that field.
Form the ring generated over the prime subring by the entries
of the matrices and of their inverses. For each marked variable
also adjoin the inverse of one nonzero entry of \(x-I\). A maximal ideal of this finitely generated
ring has finite residue field. Indeed a field finitely generated as a ring would in
characteristic zero be a number field by Zariski's lemma.
Its ring generators would all be integral over \(\Z[1/m]\)
for some \(m>0\), which cannot account for the inverses of
primes not dividing \(m\). In positive characteristic Zariski's
lemma gives finiteness. Reduction gives a finite group solution, which
would give a solution of \eqref{eq:infinite-shift} with \(h\ne1\).
\end{proof}

\section{Characteristic sets at fixed and variable folds}\label{sec:filters}
Fix \(B\ge2\) and let \(X,Y\) satisfy \eqref{eq:conditions}.
To prove Theorem~\ref{thm:skew}\textup{(\ref{it:higherfolds})},
we apply Theorem~\ref{thm:transfer} with one marked matrix \(V\).
For each required representation we construct a solution with
\(V-I\) invertible. To exclude a representation we prove that
every solution of the equations has \(V=I\).

We build \(V\) as a product of two matrices. The first can differ
from the identity only in characteristics in \(X\). The second
allows each characteristic in \(Y\setminus X\) at some size
greater than \(B\). A bound on the length of a conjugation orbit
will rule out all sizes up to \(B\) in these characteristics.

\subsection{Equations for a fixed set of characteristics}\label{subsec:fixed}
We first construct equations with a distinguished matrix \(P\).
In excluded characteristics they force \(P=I\). In permitted
characteristics we need specific diagonal matrices whose
differences from the identity are invertible.

Write \(\Delta(t)=\operatorname{diag}(t,t^{-1})\), where \(t\) is
transcendental over the prime field. We allow several independent
indeterminates. For \(n\ge2\), consider products of two diagonal
matrices, each a direct sum, up to coordinate permutation, of blocks
\(\Delta(t)\) and identity blocks. The two partitions into blocks
may differ. We denote this family by \(\mathcal D_n\), including the
identity. It contains a matrix \(P^{(n)}\) with \(P^{(n)}-I_n\)
invertible.
For even \(n\) use pairs throughout. For odd \(n\) use pairs and
one triple, taking on the triple
\[
  \operatorname{diag}(s,s^{-1},1)
  \operatorname{diag}(1,t,t^{-1})
       =\operatorname{diag}(s,t/s,t^{-1}).
\]
Each of the two diagonal factors is a commutator \([J,D]\) with
\(J^2=I_n\). On a pair use the swap matrix and
\(D=\operatorname{diag}(1,t)\). On singletons take identities.

\begin{lemma}\label{lem:filters}
There are uniform computably enumerable systems of group equations
with one distinguished variable \(P\) and the following properties.
\begin{enumerate}
\item For a prime \(p\) there is a system forcing \(P=I\) in every
finite matrix size over a division ring of characteristic \(p\).
\item For a positive integer \(h\) there is a system forcing \(P=I\)
in every finite matrix size over a division ring whose characteristic
does not divide \(h\). This includes characteristic zero.
\end{enumerate}
Each system admits the trivial solution in every characteristic.
If the characteristic differs from \(p\) in (i), or divides \(h\)
in (ii), then for every \(n\ge2\) each
prescribed \(P\in\mathcal D_n\) extends to a solution in size \(n\)
over a suitable division ring. Countably many such extensions, with
separate auxiliary variables, may be made simultaneously.
\end{lemma}

\begin{proof}
\emph{Excluding \(p\).}
Use four independent sequences of units \(R_{a,i}\) and impose
\[
 P=\prod_{a=1}^4 R_{a,0},\qquad R_{a,0}^{p^2}=I,\qquad
 R_{a,i+1}^{p}=R_{a,i}\quad(i\ge0).
\]
In characteristic \(p\), \(R_{a,i}^{p^{i+2}}=I\) makes
\(R_{a,i}-I\) nilpotent. Its nilpotency index is at most \(n\)
by the chain of images on an \(n\)-dimensional space. For
\(p^i\ge n\) this gives \(R_{a,0}=I\).

In any other characteristic work over an algebraically closed
field containing the parameters. For one pair take a primitive
\(p^2\)-th root \(\zeta\) and put \(c=\zeta+\zeta^{-1}\). Set
\[
 A=\begin{pmatrix} ct/(t+1)&1\\
                  c^2t/(t+1)^2-1&c/(t+1)
   \end{pmatrix},\qquad B=A^{-1}\Delta(t).
\]
In fact \(\det A=1\), and the diagonal entries of \(A^{-1}\Delta(t)\)
are \(ct/(t+1)\) and \(c/(t+1)\). Both matrices therefore have
determinant one and trace \(c\). Thus each is
diagonalizable with distinct eigenvalues \(\zeta,\zeta^{-1}\),
also when \(p=2\). Taking successive roots in these eigenbases
gives two sequences with \(A B=\Delta(t)\). Take direct sums
and use two sequences for each diagonal factor of \(P\).

\emph{Requiring a prime divisor of \(h\).}
Write \(P=C_1\cdots C_8\). For each factor, with separate variables,
impose
\[
 \begin{gathered}
 A_i=S^i A_0 S^{-i}\quad(i\in\Z),\quad A_0^h=I,\quad
 [A_i,A_j]=I\quad(i,j\in\Z),\\
 [U,A_i]=I\quad(i\ne0),\qquad C_a=[U,A_0].
 \end{gathered}
\]
If the characteristic does not divide \(h\), the commuting
\(A_i\) generate a finite group. Indeed, extend the center \(K\)
to a finite splitting field \(K'\) of \(x^h-1\) and act on
\(D^n\otimes_K K'\), which has dimension \(n[K':K]\) over \(D\).
The polynomial \(x^h-1\) has distinct roots. Its spectral
projections are \(D\)-linear, since the coefficients in \(K'\)
act on the second tensor factor. They commute because the \(A_i\)
commute. Refining
their common decomposition whenever one of the operators splits
a summand terminates in finitely many steps. On each final
summand every \(A_i\) acts as an \(h\)-th root of unity from \(K'\).
The action is faithful and there are at most \(n[K':K]\)
summands. Thus the group has at most \(h^{n[K':K]}\) elements.
Two conjugates \(A_i,A_j\) with \(0\le i<j\) must coincide.
Conjugating by \(S^{-i}\) gives \(A_{j-i}=A_0\), so \(C_a=I\).

Suppose now that the characteristic divides \(h\). Write
\(U_+(a)=I_2+aE_{12}\) and \(U_-(a)=I_2+aE_{21}\). Then
\[
 \Delta(t)=
 U_+(t-1)U_-(1)U_+(t^{-1}-1)U_-(-t).
\]
Applying this identity simultaneously on disjoint pairs gives
four factors for each of the two diagonal matrices defining
\(P\in\mathcal D_n\). Unpaired coordinates are fixed. For each
factor write \(C_a=I+\sum_{(r,s)\in J} b_{rs}E_{rs}\), where
\(J\) is the set of occupied off-diagonal positions. Put
\(A_i=I+\sum_{(r,s)\in J} z_{rs,i}E_{rs}\) with independent
indeterminates. All products of two matrix units from \(J\)
vanish. Hence the \(A_i\) commute and \(A_i^h=I\), since the
characteristic divides \(h\).

On the rational function field over the coefficient field take
the shift \(z_{rs,i}\mapsto z_{rs,i+1}\) and the translation
\(z_{rs,0}\mapsto z_{rs,0}+b_{rs}\) fixing the other variables.
Realize these automorphisms by conjugation with \(S,U\) in a
division ring using the free group on these symbols. This gives
\([U,A_0]=C_a\) and all the other equations. The same construction
works simultaneously for all the systems, by choosing separate
indeterminates and letting the free group on all the symbols act
on the resulting field. The matrices used in the first part belong
to the coefficient field.
\end{proof}

For a set \(X\) as in the first line of \eqref{eq:conditions}, impose the following
equations on \(P\). If \(0\in X\), use Lemma~\ref{lem:filters}(i)
for each excluded prime, with the same \(P\) in every system.
Otherwise use Lemma~\ref{lem:filters}(ii) with \(h=\prod_{p\in X}p\),
taking \(h=1\) if \(X\) is empty. These equations force \(P=I\)
outside \(X\) and admit every prescribed \(P\in\mathcal D_n\) on
\(X\). They impose no inequality on \(P\).

\subsection{A finite orbit for the varying fold}\label{sec:folds}
To realize \(Y\), we express it as an increasing union of sets
\(Y_j\) to which the preceding construction applies. The index
\(j\) will be a period of conjugation. We will use the same
equations again in Section~\ref{sec:addition}.

For the period construction alone we allow any \(B\ge1\).
Put \(J_0=4^{2B}\) and write
\(q\in Y\) as \(\exists i\ge1\,\forall s\,R(q,i,s)\) with \(R\)
computable, including the test at \(q=0\). Define
\[
 Y_j=\begin{cases}
 X,&1\le j\le J_0,\\
 X\cup\{q\in\Ch:q\le j,\ \exists i\le j,\ i\ge1,\
                      \forall s\,R(q,i,s)\},&j>J_0 .
 \end{cases}
\]
These sets increase to \(Y\). One can enumerate the primes outside
\(Y_j\) uniformly in \(j\). For \(q\notin X\) wait for the evidence
of exclusion from \(X\) and a counterexample to each of the finitely
many applicable witnesses. Impose the equations of
Lemma~\ref{lem:filters}(i) for each excluded prime. If \(0\notin X\)
one can also enumerate the indices \(j\) with \(0\notin Y_j\).
When such an index appears, impose part (ii) with
\[
              h_j=\prod_{p\in X\cup\{p\in\PP:p\le j\}}p .
\]
This is a finite product in the case in which it is used.
Every prime of \(Y_j\) divides \(h_j\). These instructions
therefore impose the equations for \(Y_j\) without deciding
membership of zero in \(Y\).

\begin{lemma}\label{lem:period}
There is a computably enumerable system of group equations with
a variable \(Z\) and the following properties. The trivial solution
is available in every characteristic.
\begin{enumerate}
\item If a solution in \(\GL_n(D)\) has \(Z\ne I\), then
\(\operatorname{char}D\in Y_m\) for some \(1\le m\le4^{2n}\).
\item If \(q\in Y_m\), there is a solution of characteristic \(q\)
in size \(2^m\) in which \(Z\) is a direct sum of copies of
\(\Delta(t)\), up to a permutation of the coordinates.
\end{enumerate}
\end{lemma}
\begin{proof}
Use a shift \(T\) and two pairs \(Q_\ell,A_\ell\), for
\(\ell=3,4\). Write \(Q_{\ell,j}=T^j Q_\ell T^{-j}\) and impose
\[
 Q_\ell^\ell=I,\quad [Q_{\ell,i},Q_{\ell,j}]=I\quad(i,j\in\Z),
 \qquad Z_j=[A_3,Q_{3,j}]=[A_4,Q_{4,j}]\quad(j\ge0).
\]
Take \(Z=Z_0\). For each \(j\ge1\) impose the equations for
\(Y_j\) on \(Z_j\). Choose \(\ell\in\{3,4\}\) with
\(\ell\cdot1_D\ne0\).
The splitting field of \(x^\ell-1\) over the center has degree at
most two. The argument in Lemma~\ref{lem:filters} bounds the group
generated by the \(Q_{\ell,j}\) by \(\ell^{2n}\). Some
\(1\le m\le4^{2n}\) therefore satisfies \(Q_{\ell,m}=Q_{\ell,0}\).
Only one of the two families needs to return, since both commutators
give the same \(Z_j\). Thus \(Z_m=Z\), proving (i).

For (ii) take \(m\) tensor factors of dimension two over an
algebraically closed field of characteristic \(q\) containing \(t\).
Let \(T\) permute the factors cyclically. For \(\ell=3,4\) put
\(c_3=-1,\ c_4=0\), and on the first factor take
\[
      Q_\ell=\begin{pmatrix}
          c_\ell/(1+t)&1\\
          c_\ell^2t/(1+t)^2-1&tc_\ell/(1+t)
      \end{pmatrix}.
\]
It has determinant one and trace \(c_\ell\), so \(Q_3^3=Q_4^4=I\)
by Cayley--Hamilton. Both \(Q_\ell\) and \(\Delta(t)Q_\ell\)
are nonscalar with the same trace and determinant. Every nonscalar
\(2\times2\) matrix over a field is cyclic, so its characteristic
polynomial determines its similarity class. Thus the matrices
are similar even in characteristics two and three. Choose \(A_\ell\)
on that factor with \(A_\ell Q_\ell A_\ell^{-1}=\Delta(t)Q_\ell\).
All these maps act trivially on the other factors.
It follows that \(Z_j=I\) for \(m\nmid j\), while for \(m\mid j\)
it acts by \(\Delta(t)\) on the first factor. Since \(q\in Y_{km}\)
for every positive \(k\), Lemma~\ref{lem:filters} supplies all
remaining variables. Tensor products here are used only over the
commutative coefficient field, before extending the division ring.
\end{proof}

\subsection{Realization with a rank-three graphic quotient}
We now combine the two systems. The product of two commutators
below admits the required diagonal values from fold two onward.
At fold one it is forced to be the identity.

\begin{proof}[Proof of Theorem~\ref{thm:skew}\textup{(\ref{it:higherfolds})}, sufficiency]
Fix \(B\ge n\ge2\). Use the equations of Section~\ref{subsec:fixed}
for \(X\) on a unit \(U\), and take the variable \(Z\) from
Lemma~\ref{lem:period}. Add
\[
       V=UZ=[J_1,D_1][J_2,D_2],\qquad
       J_1^2=J_2^2=I,\qquad V\ne I .
\]
Apply Theorem~\ref{thm:transfer}. In a scalar solution every
square root of one is central, since \((J-I)(J+I)=0\).
This would give \(V=I\), so \(\SC(N)=\varnothing\).
Suppose a representation exists at fold \(d\) in characteristic
\(q\notin X\). Then \(U=I\), hence \(Z\ne I\).
Lemma~\ref{lem:period}(i) gives \(q\in Y_m\subseteq Y\) for
some \(m\le4^{2d}\). If \(d\le B\), this would give
\(m\le4^{2B}\) and \(q\in Y_m=X\), a contradiction.

Conversely, if \(q\in X\), take any matrix size \(d\ge2\).
Set \(U=P^{(d)}\) as in Section~\ref{subsec:fixed} and take
the trivial solution \(Z=I_d\) of the period system. If
\(q\in Y\setminus X\), choose \(m\) with \(q\in Y_m\), put
\(d=2^m\), set \(U=I_d\) and use Lemma~\ref{lem:period}(ii).
In either case \(V=UZ\) belongs to \(\mathcal D_d\), so it is
a product of the required commutators. In both constructions
\(V-I_d\) is invertible. Theorem~\ref{thm:transfer} gives
a representation at fold \(d\).
\end{proof}

\section{Joint realization of characteristic sets}\label{sec:addition}
The involutions in Section~\ref{sec:filters} excluded every scalar
representation. To prescribe \(\SC(N)\) we keep the period
construction for \(Y\) and introduce one addition, \(v=u+1\).
When conjugation sends \(u\) to \(v\), its iterates send \(u\)
to \(u+j\), so the characteristic can be detected at fold one.

We encode this addition in a rank-three matroid. As in the reduction
from \(\mathrm{H10}(\Q)\), Lemma~\ref{lem:fourout} then adds four
exterior points. It puts the matroid in
\(\class_2\setminus\class_1\) and preserves the characteristic
set at every fold.

\subsection{Encoding \texorpdfstring{\(v=u+1\)}{v = u + 1}}

\begin{proposition}\label{prop:add}
Theorem~\ref{thm:transfer} holds with a rank-three simple
\(3\)-connected output matroid if we allow one additional equation
\(v=u+1\) between two distinct marked variables. The assertions
about the graphic quotient and the exterior points are omitted.
\end{proposition}
\begin{proof}
As before, adjoin \eqref{eq:infinite-shift} and \(h=[g,k]\ne1\).
Compress just the group equations, retaining the names and values
of \(u,v\). Since the passage to a larger division ring respects
addition, one can impose \(v=u+1\) afterwards. The finite group
obstruction to multilinear representations uses only the group
equations and inequalities.

As in Proposition~\ref{prop:triangle}, first replace each unmarked
variable by a product of two marked variables. The variables \(u,v\)
are already marked and remain unchanged.
Use the plane in Proposition~\ref{prop:triangle} with its three
vertices \(O_0,O_1,O_2\) restored. The sides \(ij\) contain their
two vertices. Keep the paired inputs for letters other than
\(u,v\). For these two letters use three inputs \(j,f,g'\) on
side \(01\), reading the letters as \(fj^{-1},g'j^{-1}\).
Introduce points \(k'\) on \(12\), \(\ell\) on \(02\), and \(P\)
off the sides. In addition to the word cycles prescribe the lines
\[
 \{j,k',\ell\},\qquad
 \{P,f,O_2\},\qquad \{P,\ell,O_1\},\qquad \{P,k',g'\}.
\]
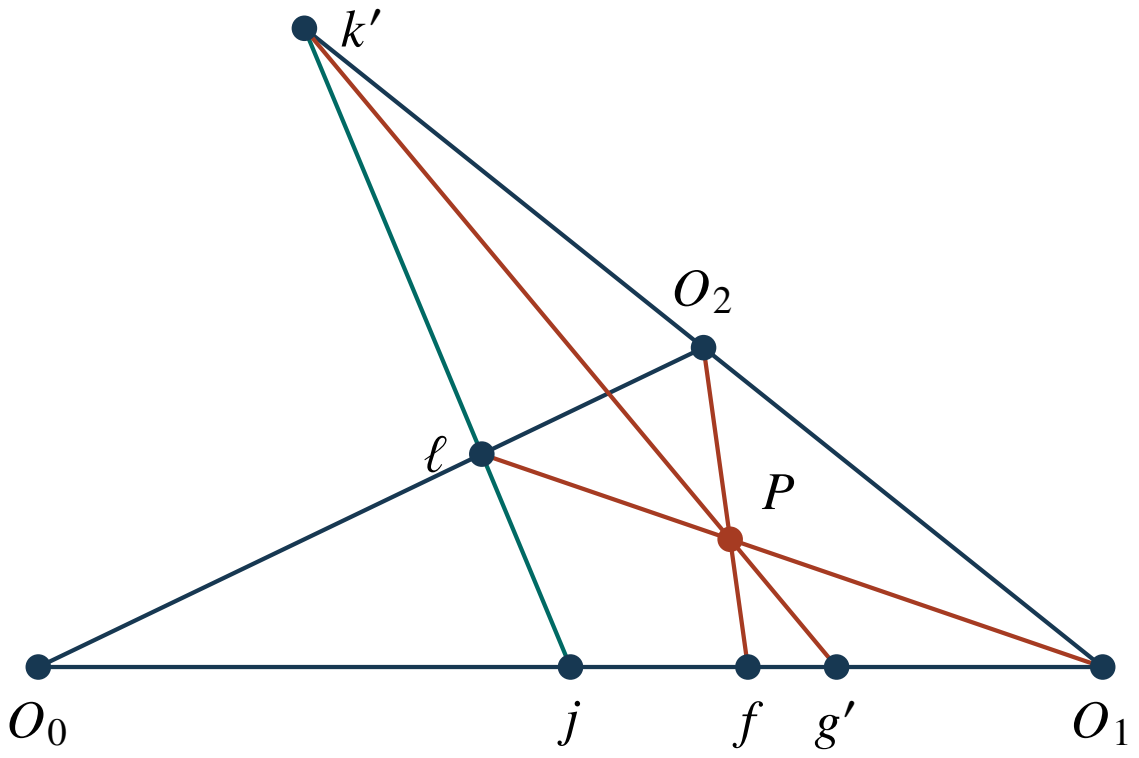
\begin{figure}[htbp]
\centering
\begin{tikzpicture}[x=.88cm,y=.88cm,every node/.style={font=\small},point/.style={circle,inner sep=1.7pt,fill=navy}]
\coordinate (A) at (0,0);\coordinate (B) at (8,0);\coordinate (C) at (5,2.4);
\coordinate (J) at (4,0);\coordinate (F) at (5.33333,0);\coordinate (G) at (6,0);
\coordinate (L) at (3.33333,1.6);\coordinate (K) at (2,4.8);\coordinate (P) at (5.2,.96);
\draw[navy,thick] (A)--(B)--(K) (A)--(C);
\draw[pine,thick] (K)--(J);
\draw[rust,thick] (F)--(C) (L)--(B) (G)--(K);
\foreach \a/\b in {A/O_0,B/O_1,J/j,F/f,G/g'}{\node[point,label=below:{$\b$}] at (\a) {};}
\node[point,label=above:{$O_2$}] at (C) {};
\node[point,label=left:{$\ell$}] at (L) {};
\node[point,label=right:{$k'$}] at (K) {};
\node[point,fill=rust,label=above right:{$P$}] at (P) {};
\end{tikzpicture}
\caption{The incidence imposing \(v=u+1\), drawn with \(u=2\)
over \(\Q\). The line through \(j,k',\ell\) normalizes the side
coordinates. The three lines through \(P\) determine the addition.}
\label{fig:add}
\end{figure}

Figure~\ref{fig:add} shows these four incidences.
No pair is prescribed twice. The three sides have at least three
points each and cannot be covered by two lines. Indeed at least
one side differs from both covering lines and intersects each in
at most one point. The resulting simple rank-three matroid is
therefore \(3\)-connected.

In any folded representation the three vertex spaces are
complementary. In these coordinates the other points on the sides
are subspaces \(L_{01}(a),L_{12}(b),L_{02}(c)\) as in
Proposition~\ref{prop:triangle}, with invertible labels. Transversals
give \(ab=c\). The first prescribed line allows changes of basis
in the vertex spaces making the labels of \(j,k',\ell\) all \(I\).
Indeed, if the labels are \(J,K,L\), then \(JK=L\), and the changes
\(I,J^{-1},L^{-1}\) act by \(a_{ij}\mapsto S_i^{-1}a_{ij}S_j\).
Write \(u,v\) for the normalized labels of \(f,g'\).
Projection of \(V_P\) to the first summand is an isomorphism
since \(\{P,O_1,O_2\}\) is a basis. The first two lines through
\(P\) therefore give
\[
                  V_P=\{(s,-su,-s):s\in D^n\}.
\]
The last requires \((s,-su,-s)=(s,-sv,0)+(0,s,-s)\), giving
\(v=u+I\). The cycles impose the group relations. Differences of
distinct inputs are invertible, which verifies all marked tests.

Conversely use those normalized labels and \(V_P\), and construct
the word cycles as in Proposition~\ref{prop:triangle}, omitting
the final rescaling by \(\sigma,\tau\).
The three special inputs have invertible pairwise differences
because \(u-I,v-I\) are units and \(v-u=I\).
For each other letter \(x\) the two inputs differ by
\((X-I)s_x\), which is invertible. Inputs belonging to different
pairs are separated by independent central indeterminates.
For transversals involving \(k'\) or \(\ell\), the only additional
equality is \(j k'=\ell\). In fact, an input times \(I\) can equal
the third-side identity only for \(j\). A product with a nonidentity
point on \(12\) involves an \(\alpha\)-variable, and every auxiliary
point on \(01\) outside the input pairs involves a \(\beta\)-variable.
Comparing the monomials in
the proof of Proposition~\ref{prop:triangle} gives invertibility
in all remaining cases.

It remains to verify the triples containing \(P\). Two points on
one side span a coordinate plane complementary to \(V_P\).
For a vertex \(O_2,O_1,O_0\) and a point on its opposite side
the respective tests are \(a-u,c-I,ub+I\). The first two pick out
\(f,\ell\), respectively. In the last, \(b=I\) gives \(v\), and
otherwise the constant term \(I\) is the leading term in the
\(\alpha\)-variables. For points on different sides elimination gives
\[
\begin{array}{c|c|l}
\text{Sides}&\text{Test}&\text{Simplification or leading term}\\ \hline
01,12 &(a-u)b-I & a-v\ (b=I),\quad -I\ (b\ne I)\\
01,02 &ua^{-1}+c^{-1}-I &ua^{-1}\ (c=I),\quad c^{-1}\ (c\ne I)\\
12,02 &c-I-ub &-ub\ (c=I),\quad -v\ (c\ne I,\ b=I),\\
      &&-I\ (c\ne I,\ b\ne I).
\end{array}
\]
In each row the left kernel of the test matrix parametrizes the
intersection of \(V_P\) with the sum of the other two spaces.
A zero matrix gives rank \(2n\), and a unit gives rank \(3n\).
For example, in the middle row, writing
\((s,-su,-s)=(x,-xa,0)+(y,0,-yc)\) forces \(x=sua^{-1}\),
\(y=sc^{-1}\). This gives the stated test upon comparing first
coordinates. For both other rows the first two coordinates
determine the summands.

Each label \(b\ne I\) or \(c\ne I\) on these sides contains a
positive power of an \(\alpha\)-variable and no negative power of
any such variable. No \(a\) contains one. Adjoining these variables
last justifies the indicated leading terms. The only dependence in the table
occurs at \(b=I,\ a=v\), as required. Thus every
prescribed line has dimension \(2n\) and every basis dimension
\(3n\), which determines the dimensions of all subsets.
\end{proof}

\subsection{Prescribing the first fold}

\begin{proof}[Proof of Theorem~\ref{thm:skew}\textup{(\ref{it:firstfold})}, sufficiency]
Fix \(B\ge1\) and a pair \(X,Y\) satisfying \eqref{eq:conditions}.
Take \(Z\) from Lemma~\ref{lem:period}. The case \(Z=I\)
will give a translation, and the case \(Z\ne I\) will be
controlled by the period.
Introduce units \(W,c,z,u,v\), mark \(u,v\), and impose
\begin{equation}\label{eq:coupling}
 z=uc,\quad W\cdot c=c,\quad v=(W\cdot u)Z,\quad v=u+I.
\end{equation}
For every prime \(p\notin X\) impose, with a separate variable \(B_p\),
\[
         B_p\cdot z=z,\qquad
         B_p\cdot(W\cdot z)= W^p\cdot z .
\]
If \(0\notin X\), put \(h=\prod_{p\in X}p\) and also require
\(W^h\cdot z=z\). All the group equations can be enumerated from
the given description of \(X,Y\).

In a solution of characteristic \(q\), if \(Z=I\), then
\(W\cdot z=z+c\), so \(W^j\cdot z=z+jc\)
for all \(j\ge1\). Comparing \(B_p\cdot(z+c)=z+B_p\cdot c\)
with \(W^p\cdot z=z+pc\) gives \(B_p\cdot c=pc\), which excludes
characteristic \(p\). In the finite case \(hc=0\) forces the
characteristic to divide \(h\). Hence \(Z=I\) implies membership
in \(X\). If \(Z\ne I\) at fold \(n\), Lemma~\ref{lem:period}(i)
gives \(q\in Y_m\subseteq Y\) for some \(m\le4^{2n}\).
For \(n\le B\), the definition of \(Y_m\) gives \(q\in X\).

For \(q\in X\) use the trivial period solution. Take algebraically
independent \(z,c\) over the prime field, \(u=zc^{-1}\) and
\(v=u+1\). Let \(W\) translate \(z\) by \(c\), fixing \(c\), and
let \(B_p\) fix \(z\) and scale \(c\) by \(p\). These are
automorphisms of the rational function field. The free group on
their symbols realizes all these actions by conjugation in a
division ring. In the finite case \(h\) is zero in this field.
This gives a scalar solution with both marked differences invertible.

For \(q\in Y\setminus X\), take the solution of the period lemma
in which \(Z\) is diagonal with entries \(t,t^{-1}\). Put
\[
        W=B_p=c=I,\quad u=z=(Z-I)^{-1},\quad v=u+I .
\]
All the conjugation equations hold. We have \(uZ=u+I\), which
gives \eqref{eq:coupling}. The matrices \(u,v,u-I,v-I\) are
invertible since \(v=uZ\), \(v-I=u\) and
\(u-I=(2I-Z)(Z-I)^{-1}\), with \(t\) transcendental.

Proposition~\ref{prop:add} gives the rank-three matroid. Direct sums
give every fold in characteristics in \(X\). Lemma~\ref{lem:fourout}
preserves the sets at all folds, and a multilinear representation
would restrict to one of the rank-three matroid.
\end{proof}

\section{Two and three expanded classes}\label{sec:geometry}
We compare the projection of Section~\ref{sec:two} with the
triangle of Section~\ref{sec:compression}, keeping the simplified
quotient fixed at \(F_7\). To pass from \(M(K_4)\) to \(F_7\) in
the triangle construction we add a fourth exterior point. Its
position determines what happens in characteristic two.

Let \(N\) be simple of rank four with a loopless quotient \(Q\)
satisfying \(\si(Q)=F_7\). Suppose that exactly two or three
classes are expanded and that their indices lie on a line of
\(F_7\). The preimage \(H\) of this line is a plane of \(N\).
Indeed, it is a proper flat containing two distinct rank-two flats.
Every triple of the four points \(O=E(N)\setminus H\) is independent
in \(Q\), hence in \(N\). Thus \(O\) is a basis or a coplanar
quadrangle.

Each of the three indices on the Fano line determines a perfect
matching on \(O\). For each edge of the matching, its union with
the corresponding class is a flat of \(N\). When two classes are
expanded, the third is the point from which we project. When all
three are expanded, each matching determines a line.

\subsection{Two expanded classes}
Theorem~\ref{thm:union} realizes every nonempty union in
\eqref{eq:union} with \(O\) a basis, since the four exterior
points in its construction are the coordinate points. The same
projection also gives the following restriction on characteristics.

\begin{corollary}\label{cor:twochar}
With exactly two expanded classes, for either position of \(O\),
\[
 \chi_{\rm lin}(N)=\SC(N)=\FSC_n(N)=\FSC(N)
                       \qquad(n\ge1).
\]
The common set is finite if it omits zero and cofinite if it contains zero.
The same equalities hold for every \(N\in\class_1\) representable
over \(\R\) but not over \(\Q\).
\end{corollary}
\begin{proof}
Theorem~\ref{thm:twoskew} identifies \(\FSC_n(N)\) with
\(\chi_{\rm lin}(N)\) for each \(n\). The finite or cofinite
alternative follows from the field case \cite{Rado,Vamos}.

For the last assertion, simplification preserves all the sets in
the display. At any fold a loop corresponds to the zero space and
parallel elements correspond to equal spaces. By
Theorem~\ref{thm:upper}, after simplification every rank-three
binary quotient is loopless, simplifies to \(F_7\) and has exactly
two expanded classes. Apply the first assertion.
\end{proof}

\subsection{Three expanded classes with independent exterior points}
Over a field of characteristic zero the three lines form a triangle.
In the coordinates of Lemma~\ref{lem:many}, one point on each side
gives a collinear triple precisely when \(xyz=-1\). These monomial
tests restrict \(\Sp(N)\) to a finite union of cyclotomic field
conditions. For matrix labels the same incidences express ordered
products, as in Proposition~\ref{prop:triangle}. In characteristic
two the three spans have a common \(n\)-space, and projection from
it again gives linear equations.

\begin{theorem}\label{thm:fano3}
Suppose that exactly three classes are expanded and \(O\) is a basis.
\begin{enumerate}
\item If a folded skew representation exists in characteristic two,
then a scalar representation exists over a field of characteristic two.
\item Among the \(3\)-connected members with no multilinear
representation, for every fixed \(n\ge2\) the possible pairs
\((\FSC_n,\FSC)\) are exactly those in \eqref{eq:conditions}
with \(2\notin Y\). The simultaneous requirements on the first
\(B\) folds in Theorem~\ref{thm:skew}\textup{(\ref{it:higherfolds})} still hold.
\end{enumerate}
\end{theorem}

\begin{proof}
\emph{The restriction in characteristic two.}
Fix an \(n\)-folded skew representation over \(D\) and put \(V=D^n\).
Take the four exterior spaces as the coordinate summands of \(V^4\)
and normalize the span of \(H\) to be the kernel of summation.
Each exterior space projects isomorphically onto the quotient by
that span, which justifies the normalization. For every edge \(ij\)
its difference space \((e_i-e_j)V\) lies in the span of the assigned
class by the flat condition. The two difference spaces in a
matching meet trivially and together span the corresponding
\(2n\)-space.

In characteristic two all three spans contain
\(W=(1,1,1,1)^t V\). Modulo \(W\), they have the three distinct
directions of the binary projective line. Each interior element
space is complementary to \(W\) in its class span, since it is
disjoint from the span of either other class. Thus its normalized
column has the form \(uI+wX\), with \(w=(1,1,1,1)^t\), a fixed
binary vector \(u\) for its class, and an endomorphism \(X\) of \(V\).
Project any four columns modulo \(W\). The projected matrix has
binary coefficients. If its binary rank is below three, the four
columns are dependent for every scalar substitution. Otherwise
elimination gives one affine linear test on the endomorphisms,
with coefficients in \(\F_2\), as in the proof of
Theorem~\ref{thm:twoskew}. Its value is zero or invertible according
as the four-set is a nonbasis or a basis. Extend the \(\F_2\)-span
of the finitely many blocks and \(I\) to \(\overline{\F}_2\).
A functional sending \(I\) to one and nonzero on the finitely
many unit tests gives the required scalar representation.

\emph{Realizing the remaining characteristics.}
Start with the plane \(H\) of Proposition~\ref{prop:triangle}. Add
a fourth exterior point \(p_3\) to \(p_0,p_1,p_2\), assigning
opposite edges to the same side. For each edge \(e\), write
\(S_e\) for its assigned side. Keep the interior lines.
The planes are \(H\), the four exterior triples, the sets
\(e\cup S_e\), the triples \(e\cup\{x\}\) for \(x\in H\setminus S_e\),
and \(\{p_i\}\cup L\) for each exterior point and each interior
line \(L\) other than a side. Each exterior vertex belongs to one
edge of each matching. Thus the list covers every noncollinear triple
exactly once, and every listed plane is closed under lines.
The basis exchange argument of Proposition~\ref{prop:triangle}
applies. The four exterior points form a basis, the seven indicated
classes give the Fano quotient, and deletion of any two points
leaves a spanning set. A rank-two set meeting the exterior consists
of at most two points, and one contained in \(H\) leaves an exterior
basis. Hence the matroid is \(3\)-connected.

Deleting \(p_3\) recovers the matroid of
Proposition~\ref{prop:triangle}. Thus every representation of the
extension restricts to one of the deletion. For the converse
construction it suffices to extend the particular representations
obtained from nondegenerate solutions, in characteristics other
than two.

Identify \(p_0,\ldots,p_3\) with the four coordinate summands in
order. In the notation of Lemma~\ref{lem:many}, use the ordered
basis \((w,u,v)\) for \(H\). Up to sign, the differences for the
matchings \(01,23\), \(12,03\) and \(02,13\) are respectively
\((u\pm w)/2\), \((u\pm v)/2\) and \((v\pm w)/2\).
Thus the edge spaces on each side are \(L_{ij}(I)\) and
\(L_{ij}(-I)\). Use the rescaled interior labels
\(\sigma a,\tau b,\sigma\tau c\) of Proposition~\ref{prop:triangle}.
Each avoids both edge labels, and the same comparison of monomials
works for a transversal containing either sign. The plane of any
three exterior points meets an interior side exactly in the
intersection for the edge of its matching in that triple. Indeed,
of the two disjoint matching edges only that edge lies in the
exterior triple. Therefore no interior element enlarges an
exterior triple to a dependent four-set. This verifies the additional
basis tests and all prescribed ranks.

Apply this construction to the systems proving
Theorem~\ref{thm:skew}\textup{(\ref{it:higherfolds})}. Restriction preserves every exclusion
and rules out multilinear representations. The preceding extension
preserves every required realization since \(2\notin Y\).
Part (i) proves the converse restriction.
\end{proof}

For example, fix \(q\in\Ch\setminus\{2\}\) and \(B\ge2\).
Taking \(X=\varnothing\) and \(Y=\{q\}\) in
Theorem~\ref{thm:fano3} gives a matroid for which \(q\) is the only
permitted characteristic and the least fold is greater than \(B\).
With two expanded classes every permitted characteristic occurs
at fold one.

\subsection{Three expanded classes with coplanar exterior points}
When \(O\) is coplanar, opposite edges in each matching have the
same direction. Two matchings give a parallelogram. The third
forces its diagonals to have the same direction, which is possible
only in characteristic two.

\begin{corollary}\label{cor:coplanar}
Suppose that exactly three classes are expanded and \(O\) is coplanar.
Then \(\FSC(N)\subseteq\{2\}\). All three pairs
\[
   (\varnothing,\varnothing),\qquad
   (\varnothing,\{2\}),\qquad (\{2\},\{2\})
\]
occur as \((\SC(N),\FSC(N))\) for simple \(3\)-connected examples
with no multilinear representation.
\end{corollary}

\begin{proof}
Let \(V=D^n\) and \(K\) be the span of the four exterior spaces in an
\(n\)-folded representation. Normalize the associated maps
\(p_i:V\to K\) to be sections of the projection along the span
of \(H\). As in the coplanar case of Theorem~\ref{thm:twoskew},
each matching span meets \(K\) in dimension \(n\). Consequently
the two differences for opposite edges have the same image.

Write \(p_0=r,\ p_1=r+u,\ p_2=r+u+v\). The images of \(u,v\)
are complementary in \(H\cap K\) by independence of the first three
exterior labels. Here \(H\) also denotes the span of the plane. The matchings \(01,23\) and \(12,03\) imply
\[
 \operatorname{im}(p_2-p_3)=\operatorname{im}u,\qquad
 \operatorname{im}(p_3-p_0)=\operatorname{im}v.
\]
The unique decomposition of \(p_2-p_0=u+v\) gives \(p_3=r+v\).
The matching \(02,13\) now forces
\(\operatorname{im}(u+v)=\operatorname{im}(v-u)\).
Thus for each \(s\in V\) there is a \(t\in V\) with
\(u(s)+v(s)=v(t)-u(t)\). Complementarity and injectivity give
\(s=-t\) and \(s=t\), so the characteristic is two.

For the examples, replace the four exterior triple planes in the
preceding construction by the single plane of all four exterior
points. Every independent triple still determines a unique plane.
Deleting any two elements leaves a spanning set. An interior line
leaves the exterior plane and at least one interior point outside
that line, and hence the complement still spans. The quotient and
connectivity arguments therefore continue to apply.

Conversely, every characteristic-two representation of the
three-exterior-point deletion extends at the same fold over the
same division ring. Normalize the sections of the three exterior
spaces as \(r,r+u,r+u+v\) and take \(p_3=r+v\). Opposite pairs
now give the same difference spaces. Thus the rank tests with
two exterior labels reduce to the corresponding tests before
extension. Each exterior triple spans \(K\), and a single exterior
point contributes \(n\) to every interior span. This verifies the
rank conditions also for subsets containing \(p_3\).

In particular, writing \(N_3\) for the deletion and \(N_4\)
for this coplanar extension, we have
\[
               \FSC_n(N_4)=\FSC_n(N_3)\cap\{2\}\qquad(n\ge1).
\]
For the first two pairs, use the matroids constructed in the proof
of Theorem~\ref{thm:skew}\textup{(\ref{it:higherfolds})} with \(X=\varnothing\)
and \(Y=\varnothing\) or \(\{2\}\).
For the last pair apply Theorem~\ref{thm:transfer} to the empty
system. The auxiliary relations \eqref{eq:infinite-shift} admit a
scalar solution in characteristic two with \(h\ne1\). In each
case deleting the fourth exterior point recovers the original
matroid, which excludes all multilinear representations.
\end{proof}

\section{Computability of characteristic sets}\label{sec:decisions}
Theorem~\ref{thm:skew}\textup{(\ref{it:higherfolds})} realizes arbitrary
\(\Sigma^0_2\) sets as \(\FSC(N)\) within \(\class_1\), but its
examples have \(\SC(N)=\varnothing\). To treat the decision problems
at fold one we need a different construction. We arrange that the
characteristic set is the same at every fold and encode an
enumeration in its excluded primes.

\subsection{One characteristic set for all folds}\label{subsec:sparse}
Raising the nontrivial \(\ell\)-th roots of unity to a power
coprime to \(\ell\) permutes their Frobenius orbits over a finite
prime field. If \(A^\ell=I\) and \(A\) is conjugate to \(A^k\),
the corresponding kernel dimensions are constant along each cycle
of the permutation induced by \(k\). In an excluded characteristic
we make each cycle longer than the matrix size.

\begin{theorem}\label{thm:sparse}
There is an infinite computable set \(T\) of odd primes with the
following property. Given an enumerator of \(W\subseteq T\), one can
construct a recursive system of group equations in countably many
variables with one inequation \(x\ne1\) such that, for every
\(q\in\Ch\), the following are equivalent.
\begin{enumerate}
\item \(q\in\{0\}\cup(T\setminus W)\).
\item The system has a solution in \(D^\times\) for some division
ring \(D\) of characteristic \(q\).
\item For some \(n\ge1\) and some division ring \(D\) of
characteristic \(q\), the equations have a solution in \(\GL_n(D)\)
with \(x\ne I_n\).
\end{enumerate}
In particular, one can effectively construct \(N\in\mathcal C_1\)
such that
\[
   \SC(N)=\FSC_n(N)=\{0\}\cup(T\setminus W)
   \qquad(n\ge1).
\]
\end{theorem}

\begin{proof}
\emph{Choice of primes.}
We construct \(T=\{p_1<p_2<\cdots\}\) and distinct auxiliary
primes \(\ell_{q,s}\) for every \(s\ge1\) and every prime \(q\le s\).
The required conditions on \(\ell=\ell_{q,s}\) are
\[
 \begin{gathered}
 \ell>p_s>s,\qquad
 2^s\mid\ell-1,\qquad
 q\bmod\ell\in(\F_\ell^\times)^{2^s},\\
 p\bmod\ell\notin(\F_\ell^\times)^2\qquad(p\in T,\ p\ne q).
 \end{gathered}
\]
At stage \(s\), choose an odd prime \(p_s\) larger than \(s\) and
all primes chosen earlier, requiring \(p_s\) to be a quadratic
nonresidue modulo every earlier auxiliary prime. The Chinese remainder theorem and
Dirichlet's theorem on primes in arithmetic progressions give
such a prime \cite[Chapter~VII, p.~545]{Neukirch}.

For each prime \(q\le s\), let
\[
  K=\Q(\zeta_{2^s},q^{1/2^s}),\qquad
  E=\Q(\sqrt{p_i}:1\le i\le s,\ p_i\ne q).
\]
The splitting field \(K\) of \(X^{2^s}-q\) is unramified outside
\(\{2,q\}\). The primes defining \(E\) have independent square classes
over \(\Q\), so all choices of signs on their square roots give
automorphisms of \(E\). Every nontrivial subfield of \(E\) contains a quadratic
field generated by the square root of a nonempty product of the
indicated odd primes. Each prime in that product ramifies in the
quadratic field. Thus \(K\cap E=\Q\), also when \(q=2\).
Both extensions are Galois. The identity on \(K\) and simultaneous
sign reversal on the indicated square roots in \(E\) therefore
determine a central element of \(\operatorname{Gal}(KE/\Q)\).
By Chebotarev's theorem applied to \(KE/\Q\) \cite[Chapter~VII, Theorem~13.4]{Neukirch},
infinitely many primes
split completely in \(K\) and have Frobenius acting by a sign
change on every indicated square root in \(E\). Choose such a
prime \(\ell_{q,s}>p_s\) distinct from the previous choices.
Splitting in \(K\) supplies all \(2^s\)-th roots of unity and a
\(2^s\)-th root of \(q\) modulo \(\ell_{q,s}\). The signs in \(E\)
give the nonresidue conditions for \(p_1,\ldots,p_s\) other than
\(q\). Subsequent choices of \(p_i\) preserve these conditions.
All choices can be made by searching for the least prime satisfying
the finite residue tests. The increasing enumeration makes \(T\)
computable.

\emph{Equations.}
Use the pair \((q,s)\) if \(q\notin T\) or if the given enumerator
has listed \(q\) within its first \(s\) steps. Thus every excluded
prime occurs for arbitrarily large \(s\), and no permitted prime
occurs. For each pair used, write \(\ell=\ell_{q,s}\) and choose
the least positive integer \(k\) generating the Sylow \(2\)-subgroup
of \(\F_\ell^\times\). Impose
\[
   A^\ell=B^\ell=1,\qquad x=AB,\qquad
   UAU^{-1}=A^k,\qquad UBU^{-1}=B^k .
\]
The variables \(A,B,U\) are indexed by the pair, and \(x\) is
common to all pairs. These equations are recursive since the test
for using a pair is decidable.

\emph{Exclusion at every fold.}
Suppose \(D\) has an excluded characteristic \(q\) and the group
equations have a solution in \(\GL_n(D)\).
Choose a pair \((q,s)\) used above with \(2^s>n\). The order of
\(k\) in \(\F_\ell^\times/\langle q\bmod\ell\rangle\) is at least
\(2^s\). Indeed, \(\langle q\bmod\ell\rangle\) is contained in the
subgroup of \(2^s\)-th powers, modulo which \(k\) has order \(2^s\).

The polynomial \(X^\ell-1\) is separable over \(\F_q\) since
\(\ell>q\). Its irreducible factors other than \(X-1\) are
\(f_C(X)=\prod_{c\in C}(X-\zeta_\ell^c)\), where \(\zeta_\ell\)
is a primitive \(\ell\)-th root and \(C\) runs through the cosets of
\(\langle q\bmod\ell\rangle\) in \(\F_\ell^\times\).
The Chinese remainder theorem over the central field \(\F_q\)
decomposes the right \(D\)-space \(D^n\) as
\[
  D^n=\ker(A-I_n)\oplus\bigoplus_C\ker f_C(A).
\]
Since \(f_C(X)\) divides \(f_{kC}(X^k)\), we have
\(\ker f_C(A)\subseteq\ker f_{kC}(A^k)\).
Conjugacy of \(A^k\) and \(A\) gives
\(\dim_D\ker f_C(A)\le\dim_D\ker f_{kC}(A)\), with equality
by iteration around each orbit.
Any nonzero summand outside \(\ker(A-I_n)\) would therefore give
at least \(2^s\) nonzero summands, a contradiction. Thus \(A=I_n\).
The same argument gives \(B=I_n\), forcing \(x=I_n\).

\emph{Scalar solutions.}
Let \(F\) be the prime field of a permitted characteristic.
For each pair used, the field \(F(\zeta_\ell)\) admits the
automorphism \(\zeta_\ell\mapsto\zeta_\ell^k\). In characteristic
zero this is cyclotomic Galois theory. In characteristic
\(p\in T\setminus W\), we have \(p\ne q,\ell\), and \(p\) is a
quadratic nonresidue modulo \(\ell\). In the cyclic group
\(\F_\ell^\times\) its order is divisible by the full \(2\)-part
of \(\ell-1\), so \(k\in\langle p\bmod\ell\rangle\) and a power
of Frobenius gives the automorphism.

Take the ring coproduct over \(F\) of two copies of \(F(\zeta_\ell)\),
with primitive roots \(A\) and \(B\) in the respective copies.
Neither root lies in \(F\), since the automorphism moves it.
The powers \((AB)^j\), \(j\ge0\), are linearly independent over
\(F\) by the coproduct normal form \cite[Proposition~4.1]{Bergman}.
Indeed, in each factor choose a basis over \(F\) containing \(1\)
and the chosen root. The words \((AB)^j\) are reduced alternating
words of different lengths \(2j\).
The simultaneous automorphism of the two factors extends to the
universal division ring of fractions. A skew Laurent series
extension realizes it by conjugation with \(U\). This gives all
equations for the pair, with \(AB\) transcendental over \(F\).

Finally amalgamate these division rings over the common subfield
\(F(x)\), embedding \(x\) as the corresponding \(AB\) in each.
Form the ring coproduct over \(F(x)\) and pass to its universal
division ring of fractions as in Section~\ref{subsec:extensions}.
Each factor embeds even though \(F(x)\) need not be central.
In particular \(x\ne1\).
This proves the scalar existence assertion. Scalar solutions give
matrix solutions by diagonal repetition. The claimed matroid now
follows from Theorem~\ref{thm:transfer}.
\end{proof}

\subsection{Upper bounds and reductions}

\begin{proof}[Proof of Theorem~\ref{thm:complexity}]
The first assertion follows from Theorems~\ref{thm:sparse}
and~\ref{thm:transfer}. Taking \(W\) to be a c.e.\ noncomputable
subset of \(T\) gives a single matroid with noncomputable \(\SC\).
Membership in either input class is decidable by enumerating
binary matrices of ranks two and three on the given ground set
and checking the flat condition. For the upper bounds use
\eqref{eq:proof-search}.
For a fixed fold, part (i) asks whether
\[
       \exists p\in\PP\setminus C\ \forall s\ \mathcal R(N,n,p,s).
\]
For the union over folds add an existential quantifier on \(n\).
The two predicates in (iii) have the same quantifier form.
Finiteness for the union in (ii) is expressed by
\[
 \exists k\ \forall p\in\PP\ \forall n\ge1\ \exists s\
 \bigl(p\le k\ \lor\ \neg\mathcal R(N,n,p,s)\bigr).
\]
For a fixed fold omit the quantifier on \(n\).

For hardness in (i) and (ii), enumerate \(T\setminus C\) increasingly
as \(p_0,p_1,\ldots\), using the computable set of
Theorem~\ref{thm:sparse}. Take \(C=\varnothing\) in (ii).
For any computable predicate \(R\) and input \(a\), enumerate
\[
 W_a=(T\cap C)\cup\{p_i:\exists s\ \neg R(a,i,s)\}.
\]
The matroid for \(W_a\) permits a prime outside \(C\) exactly when
\(\exists i\,\forall s\,R(a,i,s)\). For (ii), take a standard
effective enumeration \((U_e)_e\) of the c.e.\ subsets of
\(\mathbb N\), and put \(W_e=\{p_i:i\in U_e\}\).
The allowed primes are finite precisely when \(U_e\) is cofinite,
a \(\Sigma^0_3\)-complete test \cite[Theorem~4.3.3]{Soare}.
Taking complements gives the infinitude result. For the class
\(\class_2\setminus\class_1\) use Theorem~\ref{thm:skew}\textup{(\ref{it:firstfold})}
with \(X=Y=\{0\}\cup(T\setminus W)\) in both reductions.
All these examples admit characteristic zero at fold one.

For (iii), fix a characteristic \(q\) and a \(\Sigma^0_2\) set
\(A\). Use \(X=\varnothing\) and
\(Y_a=\{c\in\Ch:c=q\text{ and }a\in A\}\).
A predicate defining \(Y_a\) can be produced from \(a\) without
deciding \(a\in A\). Apply the respective parts of
Theorem~\ref{thm:skew}, using \textup{(\ref{it:higherfolds})} for
\(\class_1\) and \textup{(\ref{it:firstfold})} for
\(\class_2\setminus\class_1\). Then
\[
       a\in A\iff q\in\FSC(N_a)\iff\FSC(N_a)\ne\varnothing .
\]
The constructions give the required connectivity and the absence
of multilinear representations. If one additionally requires a
graphic rank-three quotient in \(\class_1\), the same reductions
apply unchanged.
\end{proof}

There is even a single matroid with this graphic quotient
for which no total computable function of \(p\) bounds the
least fold realizing each permitted prime \(p\). Indeed take a c.e.\
undecidable set of primes for \(Y\) and \(X=\varnothing\) in
Theorem~\ref{thm:skew}\textup{(\ref{it:higherfolds})}. A computable bound would enumerate the
complement by waiting for contradictions at all folds up to that
bound. Both the set and its complement would then be c.e.,
contrary to undecidability \cite[Theorem~2.1.14]{Soare}.

\subsection*{The first fold}
Which pairs in \eqref{eq:conditions} occur as \((\SC(N),\FSC(N))\)
in \(\class_1\)? Even the case \(X=Y\) with \(0\in X\) remains of
interest. The computable set \(T\) in Theorem~\ref{thm:sparse}
ensures that the cyclotomic conjugations are compatible in all
permitted characteristics. Can one prescribe an arbitrary c.e.\
set of excluded primes without restricting the permitted primes
to \(T\)?

\section*{Declaration of generative AI use}
In December 2026, the authors used OpenAI’s ChatGPT and Codex to
develop mathematical constructions and arguments, check proofs,
and write code for exact computations. These tools also assisted
with literature searches and the preparation of the manuscript.

\end{document}